\documentclass[a4paper,12pt]{amsart}
\usepackage[utf8]{inputenc}
\usepackage{amsthm}
\usepackage{amsmath}
\usepackage{bm}
\usepackage{soul}
\usepackage{enumitem}
\usepackage{amsfonts}
\usepackage{amssymb}
\usepackage{mathtools}
\usepackage{appendix}
\usepackage{mathrsfs}
\usepackage{setspace}
\usepackage{comment}
\usepackage{xcolor}
\usepackage{todonotes}
 \usepackage{ulem}
\usepackage{thmtools} 
\usepackage[foot]{amsaddr} 
\usepackage{appendix}
\RequirePackage[a4paper,top=2.54cm,bottom=2.54cm,left=1.90cm,right=1.90cm,%
                headsep=1em,includehead,includefoot]{geometry}
\usepackage[pdfdisplaydoctitle,colorlinks,breaklinks,urlcolor=blue,linkcolor=blue,citecolor=blue]{hyperref} 
\usepackage[nameinlink,capitalise]{cleveref}

\newcommand{\vertvert}[1]{\left\|#1\right\|}

\providecommand{\U}[1]{\protect\rule{.1in}{.1in}}
\newtheorem{theorem}{Theorem}

\newtheorem{corollary}[theorem]{Corollary}

\newtheorem{definition}[theorem]{Definition}

\newtheorem{lemma}[theorem]{Lemma}

\newtheorem{proposition}[theorem]{Proposition}
\newtheorem{remark}[theorem]{Remark}

\newcommand{\divg}{\operatorname{div}}
\newcommand{\curl}{\operatorname{curl}}
\newcommand{\tr}{\operatorname{tr}}
\newcommand{\supp}{\operatorname{supp}}

\newcommand{\norm}[1]{\left\|#1\right\|}

\title[Measure-Valued   solutions and  singular limits of second-grade fluids]{Second-grade fluids  with low-regularity data: measure-valued solutions and singular limits towards Navier-Stokes and Euler equations}

\author[Yassine Tahraoui]{Yassine Tahraoui}
\address{Scuola Normale Superiore, Piazza dei Cavalieri, 7, 56126 Pisa, Italy}
\email{\href{mailto:yassine.tahraoui at sns.it}{yassine.tahraoui at sns.it}}
\date\today

\date{\today}

\keywords{Second-grade fluid,  Non-Newtonian   fluid, Generalised Young measures, Weak-strong uniqueness, Singular-limit, Navier-Stokes equations, Euler equations}
\subjclass{35A01, 35B25, 35Q35, 76A05}

\begin{document}
\maketitle
\begin{abstract}
We establish the existence of measure-valued solutions to the second-grade fluid equations in bounded domains in both two and three spatial dimensions, subject to homogeneous Dirichlet boundary conditions, with initial data in \(H^1\) and forcing terms in \(L^2\). These solutions satisfy the energy inequality and obey a weak-strong uniqueness principle.
As a consequence of this framework, we establish the convergence, as the elastic parameter tends to zero, of the corresponding solutions towards Leray solutions of the Navier–Stokes equations in bounded domains with homogeneous Dirichlet boundary conditions. Furthermore, we prove convergence towards admissible measure-valued solutions of the incompressible Euler equations as both the elastic parameter and the viscosity tend to zero.
Our approach relies on a suitable regularization of the second-grade fluid equations, the theory of generalized Young measures, and appropriate energy estimates.
\end{abstract}
\tableofcontents
\section{Introduction}
  Most studies on fluid dynamics have been devoted to newtonian fluids, which are characterized by the classical Newton's  law of viscosity,
establishing a linear relation between the shear stress and the strain rate, and given by Navier-Stokes equations. However,
many real fluids exhibit nonlinear viscoelastic behavior and therefore deviate from Newton's law of viscosity. Such fluids are commonly referred to as non-Newtonian fluids. Their mathematical modeling, particularly when accounting for memory effects and elastic relaxation phenomena, poses significant analytical challenges at the intersection of classical fluid mechanics and continuum mechanics. Among the various differential-type constitutive models, the incompressible second-grade fluid model occupies a prominent position owing to its thermodynamic foundations, established by Dunn and Fosdick \cite{DF74}. The governing equations, in the presence of external force $f$  are given by:
\begin{equation}\tag{SGE$_{\alpha,\nu}$}\label{eq:intro_SG}
\left\{
\begin{aligned}
&\partial_t (u - \alpha \Delta u) + (u \cdot \nabla)(u - \alpha \Delta u) +(\nabla u)^T (u - \alpha \Delta u) \\ &\quad= \nu \Delta u+f- \nabla P, \quad \divg u = 0,\\ &u(0,x) = u_0(x),
\end{aligned}
\right.
\end{equation}
where $u\in \mathbb{R}^d$ denotes the velocity field, $P$ is the scalar pressure, $\nu \geq 0$ represents the kinematic viscosity, and $\alpha > 0$ is a material parameter tracking elastic relaxation and  describing the second-grade effects, see \textit{e.g.}  \cite{cioranescu2016book}.  It is worth recalling that the particular case $\nu=0$ corresponds to  \textit{Lagrangian averaged Euler equations} (Euler-$\alpha$ equations) introduced in \cite{Hol-Mar-Rat-98}, which describes also a geodesic motion on volume-preserving diffeomorphisms with an \(H^{1}\)-type velocity metric. 
On a spatial domain $D \subset \mathbb{R}^d$ ($d=2,3$) with boundary $\partial D$,  the boundary condition is crucial. In this work, we consider  no-slip boundary condition namely
\begin{align}\label{BC-introduction}
  \text{Dirichlet boundary condition: }  u\vert_{\partial D}=0.
\end{align}

When testing the system \eqref{eq:intro_SG} formally against the velocity field itself, the non-linear convective and stretching profiles enjoy a  geometric cancellation due to the incompressibility constraint $\divg u=0$. This yields the standard kinetic-elastic energy balance identity:
\begin{equation}\label{eq:intro_energy}
\frac{1}{2}\frac{d}{dt}
\left(
\|u(t)\|_{2}^2
+\alpha\|\nabla u(t)\|_{2}^2
\right)
+\nu\|\nabla u(t)\|_{2}^2
=(f,u),
\end{equation}

Assume that $f\in L^2(D)^d$ and $u_0\in V=\{ v:  v\in H^1_0(D)^d, \operatorname{div} v=0\}$ (see \autoref{function-setting}),
integrating \eqref{eq:intro_energy} in  the time interval $[0,T]$ reveals the natural physical boundaries of the problem. It guarantees that any physically meaningful solution must reside in the space $L^\infty(0,T; H^1(D)^d).$
On the other hand,  real-world applications  involve non-smooth initial configurations and localized external forces.
This naturally leads to the following fundamental question:
\begin{quote}\label{quote1}
\textbf{Q1:} \textit{Given $\alpha>0$ and $\nu\geq 0$. Does any finite-energy initial datum   $u_0\in V$ and  external force $f\in L^2$ generate a global weak solution  $u\in L^\infty(0,T;V)$ (in appropriate sense)
of the second-grade fluid equations \eqref{eq:intro_SG}  satisfying the natural energy inequality:
\begin{equation}\label{Energy-nequlity-Q1}
\frac{1}{2}\frac{d}{dt}
\left(
\|u(t)\|_{2}^2
+\alpha\|\nabla u(t)\|_{2}^2
\right)
+\nu\|\nabla u(t)\|_{2}^2
\leq (f,u)?
\end{equation}}
\end{quote}
Setting $\alpha=0$ and $\nu>0$ in \eqref{eq:intro_SG} and noticing that $2(\nabla u)^Tu=\nabla \vert u\vert^2$, which can be absorbed into the pressure term. We get the incompressible Navier-Stokes equations:
\begin{equation}\tag{Navier-Stokes}\label{eq:NS}
\left\{
\begin{aligned}
&\partial_t u^\nu + (u^\nu \cdot \nabla)u^\nu + \nabla \mathcal{P}^\nu = \nu \Delta u^\nu+f, \quad \divg u^\nu = 0,\\
&u^\nu(0,x) = u_0^\nu(x).
\end{aligned}
\right.
\end{equation}
It is known that a finite energy solution   to \eqref{eq:NS} exists with $L^2$-initial data and $L^2$-forcing term (see  \textit{e.g.} \cite[Ch. 3]{Temam2001navier}  and \autoref{Leray-theorm} below).
This leads to the following  question:\\
\begin{quote}
\textbf{Q2:} \textit{Does any finite-energy global weak solution $u^{\alpha,\nu}\in L^\infty(0,T;V)$  associated with initial data $u_0^{\alpha,\nu}$ and force $f$ of the second-grade fluid equations \eqref{eq:intro_SG}   converges globally-in-time to  finite energy solution    of \eqref{eq:NS} under the natural assumption $u_0^{\alpha,\nu} \to u_0^\nu$ in $L^2$, as $\alpha \downarrow 0$?}\\
\end{quote}

Next, setting $\alpha=\nu=0$  in \eqref{eq:intro_SG}, the equations reduce to the incompressible Euler equations
\begin{equation}\tag{Euler}\label{eq:Euler}
\left\{
\begin{aligned}
&\partial_t \mathbf{u} + (\mathbf{u} \cdot \nabla)\mathbf{u} + \nabla \mathcal{P} =f, \quad \divg \mathbf{u} = 0,\\
&\mathbf{u}(0,x) = \mathbf{u}_0(x).
\end{aligned}
\right.
\end{equation}

For \eqref{eq:Euler}, the natural boundary condition is the impermeability condition $\mathbf{u}\cdot \eta=0,$ where \(\eta\) denotes the unit outward normal vector to the boundary. Therefore, the convergence of \eqref{eq:intro_SG} with Dirichlet boundary condition \eqref{BC-introduction}  may hold away from the boundary but fail to be uniform up to the boundary, due to the formation  of boundary layers. It worth mentioning that even the general vanishing viscosity $\nu \downarrow 0$ in \eqref{eq:NS} in 3D, for bounded domains with the boundary conditions \eqref{BC-introduction}, remains a delicate open problem.  However, the result of DiPerna and Majda \cite{Diperna1987,Diperna1987-3D} ensures,  even in 3D, one can extract a subsequence of finite energy weak solutions of \eqref{eq:NS}, as the viscosity tends to zero, which converges to   measure-valued solution with finite energy of the incompressible Euler equations. This leads to the following question:\\
\begin{quote}
\textbf{Q3:} \textit{Does any finite-energy global weak solution of the second-grade fluid equations \eqref{eq:intro_SG}   converges globally-in-time to   measure-valued solution  with finite energy   of \eqref{eq:Euler} under the  assumption $u_0^{\alpha,\nu} \to \mathbf{u}_0$ in $L^2$, as $\alpha,\nu \downarrow 0$?}\\
\end{quote}

In this work, we address the aforementioned questions. More specifically, we build upon the framework developed to answer \textbf{Q1} in order to investigate \textbf{Q2} and \textbf{Q3}. We next briefly present our main contributions and discuss their novelty in comparison with existing results.

\subsection{Our contribution}
Despite the clear boundaries set by the natural physical energy space \textit{i.e.} the solution belongs to $ L^\infty(0,T; H^1(D)^d)$, the available mathematical frameworks, to the best of our knowledge, have  been unable to construct global weak solutions using only $H^1$-initial data and provide an answer to \textbf{Q1}, we refer to \autoref{Subsetion-exit-results} for a brief description of the available results.  We just  mention the landmark existence result by Cioranescu and Ouazar \cite{CioranescuOuazar1984b}. They require highly regular  topologies, typically asking
$u_0 \in H^3(D) \text{ and } f, \operatorname{curl} f \in L^2(0,T; L^2(D)^d).$ 
The mathematical necessity for the restrictive $H^3$-solutions threshold stems directly from the convective-stretching term, which contains higher-order non-linear terms of the form:
\begin{equation}\label{eq:stretching_tensor}
\mathcal{T}(u)=(u \cdot \nabla)\Delta u +(\nabla u)^T \Delta u.
\end{equation}
When writing  \eqref{eq:stretching_tensor}  in  the sense of distribution, integrating by parts shifts one spatial derivative onto a test function, leaving behind quadratic tensors of the gradient fields. Because the physical energy identity \eqref{eq:intro_energy} only bounds the velocity gradient  in $L^2$, these quadratic variations are bounded only in $L^1$ and  approximating sequences lack weak compactness and they are vulnerable to severe high-frequency oscillations or  concentrations. To overcome this loss of compactness, classical frameworks assumed $u_0 \in H^3$, forcing the gradient to remain uniformly bounded.
\\

The first aim of this paper is to build a mathematically rigorous existence theory for second-grade fluids that directly matches physical reality by accommodating low-regularity $H^1$-initial data and $L^2$-forcing term. 
To achieve this, we adapt the generalized \textit{"measure-valued solution theory"}, originally popularized by DiPerna and Majda  in \cite{Diperna1987,Diperna1987-3D} for the Euler equations, see also \cite{Alibert1997non}. 
Instead of forcing the non-linear fields to satisfy strong functional compactness, we allow the gradient configurations to embed into a space-time parameterized probability distribution $(\nu_{t,x},  \nu^\infty_{t,x},\lambda)$. High-frequency oscillations are captured by the oscillation measure $\nu_{t,x}$, while sub-grid concentration anomalies are systematically tracked via a singular measure $\lambda$.
By establishing this framework, we prove that a global existence theory of  \textit{"measure-valued solution"} can be achieved strictly within the physical energy space $L^\infty(0,T; H^1(D)^d)$, see \autoref{Def-Add-measureVS} and  \autoref{THM-exis} for the precise mathematical formulation and statement. We emphasize that such a solution satisfies an appropriate version of the energy inequality \eqref{Energy-nequlity-Q1}. We call \textit{measure-valued solutions} satisfying  the energy inequality   \eqref{energy-inequlity-DEF} \textit{admissible measure-valued solutions}.
Furthermore, we show a relative energy inequality and thus the weak-strong uniqueness property, ensuring that this \textit{generalized measure-valued solution} remains entirely compatible with the classical solution theory of second grade fluids,  see \autoref{theorem-WSprinciple} for the weak–strong uniqueness principle and \autoref{cor-cancelations}  for situations in which oscillations do not occur and concentration effects vanish.
\\

Next, we use the  notion of \textit{admissible measure-valued solutions} of \eqref{eq:intro_SG} to attack \textbf{Q2} and \textbf{Q3}. We refer to \autoref{subsection-limits-result} for
a brief description of the available results concerning \textbf{Q2} and  \textbf{Q3}. We just mention our results, as well as their novelty  in relation to existing works. Our second result is formulated as \autoref{THM-cv-to-NS} addresses \textbf{Q2} and shows that  any \textit{admissible measure-valued solution} for \eqref{eq:intro_SG}, developed to answer \textbf{Q1}, converges strongly in $L^2(0,T;L^2(D)^d)$ to finite energy solution of \eqref{eq:NS} (see \autoref{Def-weak-sol-NS}) in 2D and, up to a subsequence, in 3D.
In contrast to the existing results, we do not assume the existence of an \(H^1\)-solution, as in \cite{Iftimie2002}, where existence cannot be established \textit{a priori} under the sole assumptions of \(H^1\)-initial data and \(L^2\)-forcing. Nor do we rely on the \(H^3\) solution theory, which would require either a smallness condition on the initial data or restrict the convergence result to a local-in-time setting like \cite{Busuioc2018}.
Therefore, \autoref{THM-cv-to-NS} significantly improves upon the results of \cite{Busuioc2018} by exploiting the existence of \textit{the measure-valued solution} constructed herein, whereas \cite{Busuioc2018} relies on the classical \(H^3\)-solution theory for second-grade fluids in addressing \textbf{Q2}.
\\

Our last result concerns \textbf{Q3}. Namely, we prove that any \textit{admissible measure-valued solution} to \eqref{eq:intro_SG}, in the sense of  \autoref{Def-Add-measureVS}, converges (up to a subsequence)  globally-in-time to   an \textit{admissible measure-valued solution} to \eqref{eq:Euler} introduced by DiPerna and Majda  in \cite{Diperna1987,Diperna1987-3D} (see \autoref{DEf-mVS-EULER} below) in both 2D and 3D domains,  if  the 
elastic parameter $\alpha$ goes to zero faster than 
the viscosity $\nu$. We refer to  \autoref{THm-cv-to-Euler} for   the precise mathematical formulation and statement. In particular, we consider two regimes, namely \eqref{assumption-link-viscosity-elastic} and \eqref{assumption-link-viscosity-elastic-2}, in order to prove \autoref{THm-cv-to-Euler}. These two regimes encompass the two regimes considered in \cite{LopesEtAl2015SecondGrade}, where a boundary-layer dissipation criterion is shown to be necessary and sufficient for strong convergence in the space \(C(0,T;L^2(D)^2)\) as \(\alpha\downarrow 0\); see \textbf{(REG2)} and \textbf{(REG3)} below.
More importantly, we establish that convergence also holds in three dimensions. To the best of our knowledge, this is the first proof of the convergence of \eqref{eq:intro_SG}, subject to Dirichlet boundary conditions, to \eqref{eq:Euler} in three dimensions.
\subsection{Proof strategy and technical challenges}
A first important aspect of our analysis concerns the regularity of the initial data and the force term. Unlike classical approaches  \textit{e.g.} \cite{CioranescuOuazar1984a} to second-grade fluid equations, which typically rely on higher-order formulations and require correspondingly stronger regularity assumptions (typically $H^3$-initial data), our approach is based on a formulation that is naturally compatible with \(H^1\)-initial data. This choice is dictated by the constitutive structure of the model (see \autoref{subsection-SGconstituve} below) and its associated energy \eqref{Energy-nequlity-Q1}, rather than by a mere relaxation of the regularity assumptions in the classical theory.
The combination of these ingredients provides a measure-valued framework compatible with the natural \(H^1\)-regularity of the initial data. In particular, it enables us to establish global existence in both two and three spatial dimensions, together with the energy inequality and a weak-strong uniqueness principle.\\

The main difficulty in constructing measure-valued solutions lies in the treatment of the nonlinear terms involving the velocity gradient. Our approach relies on a mixed compactness strategy in which the approximate solutions are viewed as pairs \((u_\varepsilon,\nabla u_\varepsilon)\), but generalized Young measures are associated only with the gradient component. More precisely, the velocity sequence is shown to be strongly compact, in suitable function spaces, by means of the Aubin–Lions–Simon compactness theorem, whereas the possible oscillations and concentrations of the gradients are captured through a generalized Young measure. In particular, we prove in the first step:
\[
    u_\varepsilon \longrightarrow u \quad \text{strongly in } C(0,T;L^2(D)^d), \qquad 
    \nabla u_\varepsilon \overset{\ast}{\rightharpoonup} \nabla u \quad \text{ in } L^\infty(0,T;L^2(D)^{d^2}).
\]
However, we need to pass to the limit in terms like $
(\nabla u_\varepsilon)^T\nabla u_\varepsilon-\nabla u_\varepsilon(\nabla u_\varepsilon)^T$ and the weak convergence mentioned above does not allow us to do so.
Therefore, the generalized Young measure $\boldsymbol{\mu} = (\mu_{t,x}, \lambda_{t,x}, \mu^\infty_{t,x})$ is associated exclusively with the sequence of gradients $\{\nabla u_\varepsilon\}$, rather than with the joint pair $\{(u_\varepsilon, \nabla u_\varepsilon)\}$. 
It is worth noticing that 
this decoupling occurs because strong convergence of $\{u_\varepsilon\}$ rules out both oscillations and concentrations in the lower-order term. Consequently, any joint Young measure generated by $(u_\varepsilon, \nabla u_\varepsilon)$ would simply split as a product with a Dirac mass $\delta_{u(t,x)}$ in the first variable, leaving $\boldsymbol{\mu}$ to capture solely the oscillatory and concentration behavior of $\{\nabla u_\varepsilon\}$.
\\


A crucial point in this construction is the identification of the first moment of the resulting Young measure with the gradient of the limiting velocity. Indeed, combining the weak convergence of the gradients with the compactness properties of the velocity sequence, we show that the barycentre of the Young measure coincides with \(\nabla u\), namely
\[
\int_{\mathbb R^{d\times d}}\xi\,d\mu_{t,x}(\xi)
=\nabla u(t,x).
\]
 This compatibility ensures that the measure-valued gradient retains its underlying differential structure and is not an independent measure-valued variable.
This construction differs from the more standard applications of Young-measure theory to fluid equations, such as the incompressible Euler equations \cite{Diperna1987}, where the Young measure is directly associated with the velocity sequence and captures its possible oscillations and concentrations. In our setting, the separation between the velocity and its gradient is essential: it exploits the different compactness properties of these two quantities and provides a measure-valued formulation compatible with the natural \(H^1\)-regularity of the second-grade fluid model.
\\

Next, by combining the strong convergence of the regularized velocities $(u_\varepsilon)$ with the representation provided by the generalized Young measure for the gradients, we can pass to the limit in the regularized energy inequality. This yields the boundedness of the measure-valued energy \eqref{energy-inequlity-DEF}, thereby  establishing the existence of \textit{ admissible measure-valued solutions}. By exploiting the boundedness of the measure-valued energy, performing suitable integrations by parts, using the free-divergence property of the solution, and invoking certain specific algebraic matrix identities,  we establish the relative energy inequality \eqref{relative-energy-inequality-MVS}, which in turn allows us to prove the weak–strong uniqueness principle.
\\

Then, by constructing a suitable approximation of the initial data as the elastic parameter tends to zero (see \autoref{lemma-approximation-initial}), and combining the energy inequality \eqref{energy-inequlity-DEF} with an appropriate estimate of the time derivative in a suitable function space (see \autoref{Lem-time-der-NS}), we establish the convergence, up to a subsequence, of solutions to \eqref{eq:intro_SG} towards solutions of \eqref{eq:NS}. In particular, in two space dimensions, the entire sequence converges owing to the uniqueness of solutions to the limiting system \eqref{eq:NS}. Once again, we emphasize that our convergence result requires neither a smallness assumption nor a restriction to finite time intervals. Finally, using a suitable approximation of the initial data and exploiting the energy inequality \eqref{energy-inequlity-DEF}, together with the assumption that $\alpha$ tends to zero faster than $\nu$, we prove the convergence of solutions of \eqref{eq:intro_SG} to an \textit{admissible measure-valued solution} of the limiting Euler system \eqref{eq:Euler}.

\subsection{Structure of the paper} 

In \autoref{Section-Literature}, we provide an overview of the mathematical results available in the literature concerning the well-posedness theory for second-grade fluids \eqref{eq:intro_SG} and their singular limits as $\alpha \to 0$ and/or $\nu \to 0$. 
\autoref{Sec:notation} collects the notation and functional framework used throughout the paper, together with a brief review of the fundamental theorem on generalized Young measures. 
\autoref{Sec3:results} is devoted to introducing the different notions of solutions considered in this work and presenting our main results. 
In \autoref{Sec:existenceMVS}, we establish the existence of \textit{admissible measure-valued solutions} to \eqref{eq:intro_SG}. The relative energy inequality is established in \autoref{Section-WSUniquness}. 
Finally, \autoref{Sec:cv-NS} and \autoref{sec-cv-Euler} are devoted to the proofs of the convergence results for the second-grade fluid equations towards the Navier–Stokes and Euler equations, respectively.

\section{Literature review }\label{Section-Literature}
This section is devoted to recalling the main results concerning second-grade fluid equations and related models. We first discuss the existence and uniqueness theory, highlighting the principal analytical frameworks and assumptions under which well-posedness has been established. We then turn to the singular-limit problems for the second-grade fluid equations \eqref{eq:intro_SG}. This  will  help  put our contributions  into perspective.
\subsection{Well-posedness of second-grade fluid equations  and related models}\label{Subsetion-exit-results}
We distinguish between the results obtained under Dirichlet boundary conditions, those established for other geometries and $\nu=0$.
\subsubsection{Second-grade fluid with no-slip boundary conditions ($u|_{\partial D} = 0$):}
 In their seminal work, Cioranescu and Ouazar \cite{CioranescuOuazar1984b,CioranescuOuazar1984a} proved global existence and uniqueness of strong solutions  to the second grade fluid equation \eqref{eq:intro_SG} with the Dirichlet boundary condition with initial data $u_0 \in H^3(D) \cap H_0^1(D)$ in 2D domains. Their method relies on a Galerkin discretization using the eigenfunctions of the fourth-order Stokes--Helmholtz operator $(1 - \alpha\Delta)$ coupled with the Leray projector. They also  established local-in-time existence and uniqueness in $H^3(D) \cap H_0^1(D)$ for arbitrary smooth initial data in 3D. Next, the authors in \cite{Cioranescu1997weak} proved 3D global-in-time existence and uniqueness in $H^3(D)$ under a smallness condition on $\|u_0\|_{H^3}$ and $\|f\|_{L^\infty(0,\infty;H^1)}$ relative to $\nu$ and $\alpha$.  See also \cite{GaldiGrobbelaarSauer1993,GaldiSequeira1994}  for  classical solutions for  \eqref{eq:intro_SG}. It should be noted that one of the main differences between two-dimensional and three-dimensional setting is the  equation of the potential vorticity $q = \operatorname{curl}(u - \alpha \Delta u)$. Namely, the potential vorticity $q$ in 2D is a scalar satisfying a transport-diffusion equation without vortex stretching:
\begin{equation}\label{eq:2d_vorticity}
\partial_t q + u \cdot \nabla q - \nu \Delta \omega = \operatorname{curl} f, \qquad \omega = \operatorname{curl} u.
\end{equation}
Because $\Delta\omega = -\frac{1}{\alpha}(q - \omega)$, the diffusion $-\nu\Delta\omega$ acts as a zero-order damping term, yielding global well-posedness. In 3D, the potential vorticity $q$ experiences vortex stretching via the term $(q \cdot \nabla)u$, preventing unconditional global regularity for arbitrary large initial data and allow only  local-in-time results.

\subsubsection{Navier-slip boundary condition and periodic torus}
  For frictionless-type  Navier boundary conditions: $u \cdot \eta = 0$ and $(\big(\nabla u+(\nabla u)^T\big)  \eta)_\tau= 0$ on $\partial D$ (where $\eta$ and $\tau$ denote, respectively, the outward unit normal vector and the tangential components at the boundary),  the authors in \cite{BusuiocRatiu2003} established the global existence and uniqueness in $H^3(D)$ in 2D and 
 proved local existence and uniqueness in $H^3(D)$, as well as global well-posedness for small initial data.
We refer also to  \cite{PaicuRaugel2013} for  results with $W^{3,p}(\mathbb{T}^2)$-initial data ($p>1$) and  \cite{paicu2011analyticity} for  the analyticity and Gevrey-class regularity of solutions to the two and three-dimensional  second-grade fluid equation on $\mathbb{T}^d$, $d=2,3$.

\subsubsection{Euler-$\alpha$ equations and related models}
In the particular case $\nu = 0$ and $f\equiv 0$, \eqref{eq:intro_SG} is also known as  the Euler-Poincaré equation associated associated with the geodesic flow  on the group of volume-preserving diffeomorphisms equipped with the right-invariant $H^1$-metric, see  \cite{HolmMarsdenRatiu1998}.  Due to the properties of the operator $1 - \alpha\Delta$, the Euler-$\alpha$ model enjoys substantially better regularity properties than the classical incompressible Euler equations \eqref{eq:Euler}.
By using  the fact that the potential vorticity $q = \operatorname{curl}(u - \alpha\Delta u)$ in 2D  satisfies $\partial_t q + u \cdot \nabla q = 0,$  the authors in  \cite{OliverShkoller2001} proved global existence and uniqueness, in $\mathbb{R}^2$ and torus $\mathbb{T}^2$,  when $q_0 \in \mathcal{M}(\mathbb{R}^2)$ is a finite Radon measure (including point vortices and vortex sheets), whereas  the 2D incompressible Euler requires $q_0 \in L^\infty$ for uniqueness  in Yudovich's class \cite{Yudovich1995uniqueness}. In \cite{Shkoller2000}, the author used Riemannian geometry on subgroups of diffeomorphisms to prove    global well-posedness in 2D with   $u_0 \in H^s(D)$ ($s > 2$)  and different boundary conditions, while the local well-posedness  holds in  3D  with $u_0 \in H^s(D)$ ($s \ge 5/2$), see also  \cite{Marsden2001global}.   We refer to  \cite{HouLi2006} for   Beale--Kato--Majda-type criterion to get the global well-posedness of smooth solutions in $\mathbb{R}^3.$
The results on  third-grade fluids, considered as generalized models of second-grade fluids, have been the subject of of many papers, without aiming to be exhaustive, we mention \cite{amrouche1997class,tahraoui2023optimal,tahraoui2024local,tahraoui2025optimal} and their references for the interested reader.


\subsection{Singular limits of  second-grade fluids  \eqref{eq:intro_SG}}\label{subsection-limits-result} The formal limits of \eqref{eq:intro_SG} are:
\begin{itemize}[leftmargin=2em]
  \item $\alpha\to0$ with $\nu>0$: the Navier--Stokes equations \eqref{eq:NS};
  \item $(\alpha,\nu)\to(0,0)$: the incompressible Euler equations \eqref{eq:Euler}.
\end{itemize}

The vanishing viscosity limit  $\nu\downarrow 0$ of the Navier-Stokes equations \eqref{eq:NS} is largely studied in the literature, whereas  the literature associated with the $\alpha\downarrow 0$ for \eqref{eq:intro_SG} problem is much smaller. Let us mention some relevant results. 
In  \cite{Iftimie2002}, the author studied the limit $\alpha\to 0$  in  \eqref{eq:intro_SG} to a weak Leray solution of
Navier--Stokes with positive viscosity  on $\mathbb R^d$, $d=2,3$. He proved a weak convergence of subsequence using that  $H^1$-uniform estimate is satisfied and weak convergence of initial condition.  As noticed in   \cite{Busuioc2018}, there is  a major drawback to the result of \cite{Iftimie2002}: the author assumes that the sequence of weak $H^1$-solutions exist on a time interval independent of $\alpha$ and proves convergence on any such time interval. \textit{A priori}, this not satisfied automatically in 3D when relying on $H^3$-solution theory and   \cite{Busuioc2018} investigates the  convergence to Navier--Stokes, as $\alpha\to0$,  in  smooth bounded   subset of $\mathbb R^3$ with no-slip boundary conditions and fixed $\nu>0$.  However, it is possible to prove the convergence either with  small initial velocity in appropriate norms or  local-in-time convergence for general data, on an interval whose length is controlled by the initial $H^1$-norm. It is worth to mention that the above result \cite{Iftimie2002,Busuioc2018} rely on solution theory of second grade fluids with $H^3$-initial data.
We refer also to  \cite{Arada2016} for  convergence to Navier--Stokes solutions as $\alpha\to0$ in 2D with  Navier-slip boundary conditions. \\


Concerning the limit $\alpha \downarrow 0$  in \eqref{eq:intro_SG} with $\nu=0$. The authors in 
\cite{LinshizTiti2010} proved the  convergence of smooth Euler--$\alpha$ solutions to the corresponding Euler solution in Sobolev spaces
$H^s(\mathbb{R}^d)$ for $s>d/2+1$. 
In  \cite{BusuiocEtAl2012}, the author studied both the Euler--$\alpha$ limit and the joint $(\alpha,\nu)\to(0,0)$ limit of second-grade fluids in  2D and 3D bounded domains with Navier boundary conditions and $H^3$-initial data. We also refer to \cite{LopesEtAl2015EulerAlpha} for  the limit $\alpha\downarrow 0$ and $\nu=0$ in 2D, $H^3$-initial data and  Dirichlet conditions, whereas the limiting Euler solution satisfies the impermeability conditions.
\par
In \cite{LopesEtAl2015SecondGrade}, the authors consider the joint limit $(\alpha,\nu) \downarrow (0,0)$ in 2D and  Dirichlet   boundary conditions. They  prove strong $L^2$ convergence to a smooth Euler solution in different regimes, in the frame of  $H^3$-solution theory. They distinguish three regimes:
\begin{itemize}
 \item[\textbf{(REG1)}] $\nu=O(\alpha)$:  under appropriate assumptions on the initial  data and particular behavior with respect to $\alpha$ in some norms, it is possible to get 
 second-grade-to-Euler strong convergence  in $C(0,T;L^2(D)^2)$ as  $\alpha\downarrow 0$. \\
 
 \item[\textbf{(REG2)}] $\displaystyle\lim_{\alpha \to 0} \dfrac{\nu}{\alpha}=\infty$ and  $\alpha\ll\nu=O(\alpha^{3/5})$: a boundary-layer dissipation criterion
 is necessary and sufficient for  strong convergence in the space $C(0,T;L^2(D)^2)$ as  $\alpha\downarrow 0$.\\
 
 \item[\textbf{(REG3)}] $\alpha=O(\nu^3)$: the model is sufficiently close to the
 Navier--Stokes regime for a Kato-type criterion to get strong convergence in the space $C(0,T;L^2(D)^2)$ as  $\nu\downarrow 0$.\\
\end{itemize}

Next, \cite{BusuiocEtAl2016} addresses the 3D bounded-domain  under frictionless Navier boundary conditions  and  prove existence on a time interval independent of sufficiently small $\alpha$. Then, they prove the convergence  to Euler in $L^2$ on that interval.  In \cite{BusuiocIftimie2017},   the authors construct global solutions in 2D  smooth bounded domain with no-slip Dirichlet conditions and extract subsequences converging to weak Euler solutions with $L^p$ ($1<p<\infty$) vorticity.  In particular, they prove  that one cannot hope to get the convergence of   second grade fluids if $\nu$ and $\alpha$ are of the same size only, similar to \textbf{(REG1)} above. But if $\nu$ is slightly smaller in size than $\alpha$ such as $\nu\leq \alpha^{1+\varepsilon}$ for some $\varepsilon>0$ and the initial vorticity is bounded in $L^p(D)$ then the convergence to the Euler equations holds in $L^\infty(0,T;L^2(D)^2).$ 
We refer also to  \cite{BusuiocEtAl2020} for 2D half-plane with no-slip boundary conditions and non negative initial vorticity that is a bounded Radon measure in $H^{-1}$,  see also \cite{Zang2018} for 3D periodic domain and the smooth Euler solution.
\section{Notation and preliminaries}\label{Sec:notation}
Throughout the paper, we use  the following notation:\\
 $D \subset \mathbb{R}^d$ ($d=2,3$):  a bounded  open  domain with a smooth  (at least $C^3$)  boundary $\partial D$,  $T > 0$ denote a finite time horizon and  $Q_T:=(0,T)\times D.$  In the sequel, $\overline{D}$ denote the closure of $D$.
Recall that 
$\mathbb{R}^{d\times d}\simeq \mathbf{M}_{d\times d}(\mathbb{R}),$ where  $\mathbf{M}_{d\times d}(\mathbb{R})$ represents the set of all $d\times d$ square matrices with real number entries. For given integer $\ell$, $\mathbb{S}^{\ell-1}$ denotes the unit sphere in $\mathbb{R}^{\ell}$ \textit{i.e.}
$\mathbb{S}^{\ell -1}:=\left\{
A\in\mathbb{R}^{\ell}: |A|=1
\right\}$. We use  also the symbols $\partial_j:=\frac{\partial }{\partial x_j}$ and
$\partial_t:=\frac{\partial }{\partial t}.$  \\

For a function $v:Q_T \to \mathbb{R}^d$, we define $(\nabla v)_{ij}=\partial_jv_i$,  $(\nabla v)_{ij}^T=\partial_iv_j,$ $i,j=\overline{1,d},$ $\operatorname{div} v=  \sum_{i=1}^{d} \frac{\partial v_i}{\partial x_i}.$
We denote the usual scalar product of vector fields $u, v \in \mathbb{R}^d$ by 
$
u \cdot v = \sum_{i=1}^d u_i v_i,
$
and of matrices $M = (M_{ij})_{i,j}, L = (L_{ij})_{i,j} \in \mathbf{M}_{d \times d}(\mathbb{R})$ by 
$M:L = \sum_{i,j=1}^d M_{ij} L_{ij}.$\\

Let $1\leq p\leq \infty$ and  $X$ be a Banach space. $L^p(0,T;X)$ denotes  the \textit{Bochner-Lebesgue space}  of equivalence classes of strongly measurable functions  from  $(0,T)$ into  $X$ equipped with the norms:
\begin{align*}
   & \Vert f \Vert_{L^p(0,T;X)} = \left( \int_0^T \Vert f(t) \Vert_X^p \, dt \right)^{\frac{1}{p}} < \infty, \quad  1 \le p < \infty,\\
   &\Vert f \Vert_{L^\infty(0,T;X)} = \text{ess~sup}_{t \in (0,T)} \Vert f(t) \Vert_X < \infty.
\end{align*}

In addition,  we will denote by $X^*$ the  topological dual of $X$. A map $u: [0,T] \to X$ is said to be \textit{weakly continuous} if,  the scalar-valued function $t \mapsto F(u(t)),  \forall  F \in X^*$ is continuous. We  denote this class of maps by  $C(0,T; X_w)$. \\

Let $Y$ be  a locally compact separable metric space. $C_c(Y)$ denotes the space of continuous function with compact support and $C_0(Y)$ its  completion with respect to supremum norm. 
The space of finite Radon measures, denoted by $\mathcal{M}(Y)$ can be identified with the dual space of  $C_0(Y)$. We denote by $\mathcal{M}^+(Y)$ and $\mathcal{P}(Y)$ the subspaces of positive finite measures and probability measures, respectively.
 
\subsubsection*{Functional setting}\label{function-setting}
Let $\mathcal{C}_0^\infty(D)^d$
represents the space of smooth, vector-valued functions with compact support mapping from  \(D \) to \(\mathbb{R}^{d}\).
We introduce the standard solenoidal (divergence-free) function spaces:
\begin{align*}
    \mathcal{V} &= \left\{ u \in \mathcal{C}_0^\infty(D)^d : \divg u = 0 \right\}, \\
    H &= \text{the closure of } \mathcal{V} \text{ in } L^2(D)^d, \\
    V &= \text{the closure of } \mathcal{V} \text{ in } H^1(D)^d = \left\{ u \in H^1_0(D)^d : \divg u = 0 \right\}.
\end{align*}

The space $H$ is equipped with the standard $L^2$-inner product $(\cdot,\cdot)$, while $V$ is equipped with 
$(u,z)_V:=(v(u),z)=(u,z)+\alpha(\nabla u,\nabla z)$,
we denote by $\Vert \cdot\Vert$ and $\Vert \cdot\Vert_V$   the corresponding norms. It is also clear that	the	norms	$\Vert \cdot\Vert_V$	and	 the standard $\Vert \cdot\Vert_{H^1}$	are	 equivalent for $\alpha>0$.
\\

We  recall the  Leray-Helmholtz projector $\mathbb{P}: L^2(D)^d \to H$, which is a linear bounded operator characterized by the following $L^2$-orthogonal decomposition
$v=\mathbb{P}v+\nabla \varphi,\;  \varphi \in H^1(D). $ The usual norms on the classical Lebesgue and Sobolev spaces $L^p(D)$ and $W^{m,p}(D)$ will be denoted 
by   $\|\cdot \|_p$ and 
 $\|\cdot\|_{W^{m,p}}$, respectively.
\\
 
Let $m,l$ be a strictly positive integers.
For an open or closed subset $U\subseteq \mathbb{R}^m, \mu \in \mathcal{M}^+(X)$ and open or closed subset $U\subseteq \mathbb{R}^l$, $L^\infty_w(U,\mu;\mathcal{P}(V))$ denotes the space of $\mu$-weakly*-measurable maps from $U$ into $\mathcal{P}(V)$ (see \textit{e.g.} \cite[Section 2]{Szekelyhidi2012young}).


\subsection{Generalised Young Measures}
Let $\Omega\subset \mathbb{R}^m$ be an open or closed set. 

\begin{definition}\label{Def-gYM}
A generalised Young measure on $\mathbb{R}^{\ell}$,
with parameters in $\Omega$, is a triple
$(\mu,\lambda,\mu^\infty)$
such that
\begin{align*}
\mu &\in
L^\infty_w\bigl(\Omega;\mathcal{P}(\mathbb{R}^{\ell})\bigr),\quad 
\lambda \in \mathcal{M}^+(\overline{\Omega}), \quad
\mu^\infty \in
L^\infty_w\bigl(
\overline{\Omega},\lambda;
\mathcal{P}(\mathbb{S}^{\ell-1})
\bigr).
\end{align*}
\end{definition}
\begin{remark}
    The measure $\mu$ describes oscillations, $\lambda$ describes concentrations, and $\mu^\infty$ describes
the directions of concentration.  Recall that the measure $\mu$ is
defined Lebesgue-almost everywhere in $\Omega$, whereas
$\mu^\infty$ is defined $\lambda$-almost everywhere on $\overline{\Omega}$.
Classical Young measures correspond to the special case
$\lambda=0$.
\end{remark}
It is convenient to recall the following result on \textit{generalised Young measure}. We introduce
\[
\mathcal{F}_p(\Omega)
:=
\left\{
f\in C(\Omega\times\mathbb{R}^{\ell})
:
f^\infty \text{ exists and is continuous on }
\Omega\times\mathbb{S}^{\ell-1}
\right\},
\] and
$f^\infty(y,z):= \displaystyle\lim_{\substack{y'\to y,\;z'\to z\\s\to\infty}}
\frac{f(y',sz')}{s^p} $  for $ z\in\mathbb{S}^{\ell-1}.$ We have the following  result on the  \textit{generalised Young Measures}, see \textit{e.g.} \cite[Theorem 4]{Szekelyhidi2012young}.

\begin{theorem}\label{Thm-fund-YM}
Let $p \in [1,\infty)$ and let
$(w_n)_{n\in\mathbb{N}}$ be a sequence of maps
$w_n : \Omega \to \mathbb{R}^{\ell}$ bounded in
$L^p(\Omega;\mathbb{R}^{\ell})$.
Then there exist a subsequence (not relabelled) and a
generalised Young measure $(\mu,\lambda,\mu^\infty)$ such that,
for every $f \in \mathcal{F}_p(\Omega)$,
\[
f(y,w_n(y))\,dy
\stackrel{*}{\rightharpoonup}
\langle \mu_y,f(y,\cdot)\rangle\,dy
+
\langle \mu_y^\infty,f^\infty(y,\cdot)\rangle\,\lambda
\]
in the sense of measures, where
\[
\langle \mu_y,f(y,\cdot)\rangle
:=
\int_{\mathbb{R}^{\ell}} f(y,z)\,d\mu_y(z) \text{ and }
\langle \mu_y^\infty,f^\infty(y,\cdot)\rangle
:=
\int_{\mathbb{S}^{\ell-1}}
f^\infty(y,\theta)\,d\mu_y^\infty(\theta).
\]
Moreover, $\displaystyle\int_\Omega
\langle \mu_y,|\cdot|^p\rangle\,dy < \infty.$
\end{theorem}

\section{Formulation and main results}\label{Sec3:results}
Unless stated otherwise, throughout the paper we assume that $\alpha>0$ and $\nu\geq 0$.\\

In this section, we introduce the notions of \textit{admissible $H^1$-weak solutions, measure-valued solutions}, and \textit{admissible measure-valued solutions} to the second-grade fluid equations \eqref{eq:intro_SG}. We then state the existence result for \textit{admissible measure-valued solutions} in \autoref{THM-exis}, followed by the weak–strong uniqueness principle established in \autoref{theorem-WSprinciple}. Next, we present \autoref{THM-cv-to-NS}, which establishes the convergence of solutions to the second-grade fluid equations \eqref{eq:intro_SG} towards solutions of the Navier–Stokes equations \eqref{eq:NS} as $\alpha\to 0$. Finally,  in \autoref{THm-cv-to-Euler}  we establish the convergence of \textit{admissible measure-valued solutions} to \eqref{eq:intro_SG} towards \textit{admissible measure-valued solutions} to the Euler equations \eqref{eq:Euler} as $\alpha\to 0$ and $\nu\to 0$.\\

Before introducing the different notions of solutions accommodating $H^1$-initial data, we briefly recall the derivation of the second-grade fluid equations, which provides the framework for formulating the various notions of solutions considered in this work.      
\subsection{Incompressible second grade fluid equations}\label{subsection-SGconstituve}
        The class of non-newtonian fluids of differential type has received a special attention,  since it could be related to the viscous Camassa and Holm equation, shallow water models and it  found to be useful in turbulence theory, see \cite{CH1998}. 
	In order to describe the evolution of this special type of fluids,  we consider  the velocity field $u$ of	the fluid, and introduce the Rivlin-Ericksen kinematic tensors   $A_n, n\geq 1$ (see \cite{RE55}), defined by  
			\begin{align*}
			\left\{\begin{array}{ll}
			A_1(u)&=\nabla u+\nabla u^T,
			\\A_n(u)&=\partial_tA_{n-1}(u)+u\cdot \nabla A_{n-1}(u) +A_{n-1}(u)(\nabla u)+(\nabla u)^TA_{n-1}(u), \quad n=2,3,\cdots
			\end{array}
			\right.
			\end{align*}
		The constitutive law of fluids of grade $n$ 
		reads $
		\mathbb{T}=-pI+F(A_1,\cdots,A_n),$ 
		where  $F$ is an isotropic polynomial function    of degree $n$, subject to the usual	requirement of material frame indifference. Following \cite{DF74}, the constitutive law of   second grade fluid is given by the following  relation	 
				\begin{align*}
				\mathbf{T}=-pI+\nu A_1+\alpha_1A_2+\alpha_2A_1^2,
				\end{align*}
			where $\mathbf{T}$ is the shear stress
			tensor, $\nu$  is the viscosity coefficient and	$(\alpha_i)_{1,2}$ are material moduli. It has been shown  that the Clausius-Duhem
				inequality and the assumption that the Helmholtz free energy is a minimum in
				equilibrium requires the material moduli to satisfy
				\begin{align}\label{secondlaw}
				\nu \geq 0,\quad \alpha_1+\alpha_2=0, \quad \alpha_1\geq 0. 
				\end{align}
            Since $\alpha_1=-\alpha_2\geq 0,$ set $\alpha=\alpha_1=-\alpha_2$ and the constitutive law reads
            				\begin{align*}
				\mathbf{T}=-pI+\nu A_1+\alpha (A_2-A_1^2),
				\end{align*}
        Let  $f$ be  an external force   (\textit{e.g.} the gravitational acceleration),  the momentum equations are given by
				$$\dfrac{Du}{Dt}=\partial_tu+ u\cdot \nabla u=\operatorname{div}(\mathbf{T})+ f=-\nabla p+\operatorname{div}(\nu A_1+\alpha (A_2-A_1^2))+f.$$
				For an incompressible fluid \textit{i.e.}
$
\operatorname{div} u=0,
$ we have
$\operatorname{div} A_1=\Delta u.$ Therefore, we have
\begin{align*}
    \partial_tu+ u\cdot \nabla u&=-\nabla p+\nu \Delta u+ \alpha \operatorname{div}((A_2-A_1^2))+f\\&= -\nabla p+\nu \Delta u+ \alpha \operatorname{div}(\partial_tA_{1}+u\cdot \nabla A_{1})+\alpha\operatorname{div}((\nabla u)^T\nabla u-\nabla u (\nabla u)^T)+f.
\end{align*}
Since $    \operatorname{div}(\partial_tA_{1})=\partial_t\Delta u,$ the incompressible second grade fluid equation can be written as
\begin{equation}\label{sec-grade-form2}
\left\{
\begin{aligned}
    &\partial_t(u-\alpha \Delta u)+  \operatorname{div} (u\otimes u-\alpha u\cdot \nabla[\nabla u+\nabla u^T]))\\
    &= -\nabla p+\nu \Delta u+ \alpha\operatorname{div}((\nabla u)^T\nabla u-\nabla u (\nabla u)^T)+f,\quad \divg u = 0,\\
&u\vert_{\partial D}=0,\\
&u(0,x) = u_0(x).
\end{aligned}
\right.
\end{equation}
Consequently, we obtain the form \eqref{eq:intro_SG} with $   P=p+\Phi$ such that 
 $\Phi$ is a scalar function depends only on the gradient of velocity.
Notice that 
\begin{align*}
    \operatorname{div} ( u\cdot \nabla[\nabla u+\nabla u^T]))=    \operatorname{div} ( u\cdot \nabla[\nabla u])+\nabla \widetilde{\Phi},
\end{align*}
where $\widetilde{\Phi}=\dfrac{1}{2}\nabla (\sum_{k,j=1}^d\partial_ku_j\partial_ju_k).$ Therefore, the gradient term can be absorbed into the pressure by defining $\pi=P-\dfrac{\alpha}{2}\widetilde{\Phi},$  and   \eqref{sec-grade-form2} becomes 
\begin{equation}\label{sec-grade-form2-M}\tag{SGE}
\left\{
\begin{aligned}
    &\partial_t(u-\alpha \Delta u)+  \operatorname{div} (u\otimes u-\alpha u\cdot \nabla[\nabla u]))\\
    &= -\nabla \pi+\nu \Delta u+ \alpha\operatorname{div}((\nabla u)^T\nabla u-\nabla u (\nabla u)^T)+f, \quad \divg u = 0,\\
&u\vert_{\partial D}=0,\\
&u(0,x) = u_0(x).
\end{aligned}
\right.
\end{equation}

As conclusion, \eqref{sec-grade-form2-M} and \eqref{eq:intro_SG} with  the boundary conditions \eqref{BC-introduction} are two equivalent forms of the second-grade fluid equation. Hence, we use \eqref{sec-grade-form2-M} to formulate notions of solution that accommodate \(H^1\)-initial data.

\subsection{Measure valued solutions for second-grade fluids}	
By using \eqref{sec-grade-form2-M}, we are in position to give the definition of $H^1$-weak solution.
\begin{definition}[Admissible  $H^1$-weak solution]\label{weak-solution-def}
Let $u_0\in V$ and $f\in L^2(D)^d.$ 
A vector field
$$
u\in L^\infty\bigl(0,T;V\bigr)
\cap C\bigl([0,T];H^1_{w}(D)^d\bigr) 
$$
is called a weak solution of \eqref{sec-grade-form2-M}
if:
\begin{enumerate}
\item  for every $\varphi\in C_c^\infty([0,T)\times D)^d,$ $
\operatorname{div}\varphi=0,$
the following identity holds:
\begin{equation*}
\label{eq:weak-formulation}
\begin{aligned}
&-\int_0^T
\left[
\int_{D}u\cdot\partial_t\varphi\,dx
+\alpha\int_{D}
\nabla u:\nabla\partial_t\varphi\,dx
\right]dt
-\int_{D}
\left(
u_0\cdot\varphi(0)
+\alpha\nabla u_0:\nabla\varphi(0)
\right)dx
\\
&\quad
-\int_0^T\int_{D}
(u\otimes u):\nabla\varphi\,dx\,dt
-\alpha\sum_{i,j,k=1}^{d}
\int_0^T\int_{D}
u_k\,\partial_j u_i\,
\partial_k\partial_j\varphi_i
\,dx\,dt
\\
&\quad
+\nu\int_0^T\int_{D}
\nabla u:\nabla\varphi\,dx\,dt
+\alpha\int_0^T\int_{D}
\left[
(\nabla u)^T\nabla u
-\nabla u(\nabla u)^T
\right]:\nabla\varphi\,dx\,dt=
\int_0^T( f,\varphi)\,dt.
\end{aligned}
\end{equation*}
\item   $u$ satisfies the $H^1$-energy inequality
\begin{align*}
\frac12\left(
\|u(t)\|_{L^2(D)}^2
+\alpha\|\nabla u(t)\|_{L^2(D)}^2
\right)
&+\nu\int_0^t
\|\nabla u(s)\|_{L^2(D)}^2\,ds
\\&\leq
\frac{1}{2}\left(
\|u_0\|_{L^2(D)}^2
+\alpha\|\nabla u_0\|_{L^2(D)}^2
\right)
+\int_0^t\int_D f u \,dx\,dt
\end{align*}
for almost every $t\in[0,T]$.
\end{enumerate}
\end{definition}
Although it is possible to formulate an $H^1$-valued weak solution to
\eqref{sec-grade-form2-M} in the sense of \autoref{weak-solution-def}, the construction of such solution requires
passing to the limit in a suitable regularized or approximate problem.
At the $H^1$-level, however, the available \textit{a priori} estimates are not
sufficient to handle the nonlinear term
\begin{equation*}
(\nabla u)^T\nabla u-\nabla u(\nabla u)^T.
\end{equation*}
Indeed, an $H^1$-bound on $u$ yields only an $L^2$-bound on $\nabla u$, and hence an $L^1$-bound on the quadratic terms above. Such a bound is not strong enough to ensure weak continuity of the nonlinear expression under the weak convergence generated by the approximation scheme. Consequently, one cannot, in general, identify the weak limit of these nonlinear terms with the corresponding nonlinear expression evaluated at the weak limit $u$. This lack of compactness may lead to oscillation and concentration effects in the sequence of approximations. To capture these effects and describe the limiting behavior of the nonlinear quantities, it is therefore natural to employ the framework of \textit{generalized Young measures} and to introduce the notion of \textit{measure-valued solution}.
\begin{definition}[Measure-valued solution]\label{Def-MeasureVS} Let $u_0\in V$ and $f\in L^2(D)^d.$ 
A quadruple $\left(
u,\mu,\lambda,\mu^\infty
\right)$
is called a \textit{measure-valued solution} to
\eqref{sec-grade-form2-M} if:
\begin{enumerate}
    \item the following regularity holds
    \begin{align*}
&u\in
L^\infty\bigl(0,T;V\bigr)
\cap
C\bigl(0,T;V_w\bigr)\cap C([0,T];H), \partial_t u  \in  L^2(0, T; \mathbf{H}^{-1}(D)),\\  
&\mu \in
L^\infty_w\bigl(Q_T;\mathcal{P}(\mathbb{R}^{d\times d})\bigr),\quad 
\lambda \in \mathcal{M}^+(\overline{Q_T}), \quad
\mu^\infty \in
L^\infty_w\bigl(
\overline{Q_T},\lambda;
\mathcal{P}(\mathbb{S}^{d^2-1})
\bigr).
\end{align*}
\item The Young measure is linked to the velocity field through the barycenter relation
\begin{equation}
\label{eq:MV-barycenter}
\nabla u(t,x)
=
\left\langle
\mu_{t,x},A
\right\rangle= 
\int_{\mathbb{R}^{d^2}} A\,d\mu_{t,x}(A)
\qquad
\text{for a.e. }(t,x)\in Q_T.
\end{equation}
\item For every
$
\varphi\in
C_c^\infty([0,T)\times D)^d,
\quad
\operatorname{div}\varphi=0,
$ we have
\begin{equation}
\label{eq:MV-weak}
\begin{aligned}
&-\int_0^T\int_{D}
[u\cdot\partial_t\varphi+\alpha
\left\langle
\mu,A
\right\rangle:\nabla\partial_t\varphi]\,dx\,dt
-\int_{D}[
u_0\cdot\varphi(0)\,+\alpha
\nabla u_0:\nabla\varphi(0)]\,dx
\\
&\quad
-\int_0^T\int_{D}
(u\otimes u):\nabla\varphi\,dx\,dt
-\alpha
\sum_{i,j,k=1}^{d}
\int_0^T\int_{D}
u_k\, \left\langle
\mu,A
\right\rangle_{ij}
\partial_k\partial_j\varphi_i\,dx\,dt
\\
&\quad
+\alpha
\int_{Q_T}
\left\langle
\mu,
A^TA-AA^T
\right\rangle
:\nabla\varphi\,dx\,dt
+\alpha
\int_{Q_T}
\left\langle
\mu^\infty,
\theta^T\theta-\theta\theta^T
\right\rangle
:\nabla\varphi\,d\lambda
\\
&\quad
+\nu
\int_0^T\int_{D}
\left\langle
\mu,A
\right\rangle:\nabla\varphi\,dx\,dt=
\int_0^T
( f,\varphi)dt.
\end{aligned}
\end{equation}

\end{enumerate}
\end{definition}

\begin{remark}\label{Rmk-test-function-extention}
    Taking into account the regularity of the solution( point (1) in \autoref{Def-MeasureVS} above), we can make sense to \eqref{eq:MV-weak}  taking test function $\varphi\in C([0,T],H^3(D)^d\cap V)$ such that $ \varphi^\prime \in L^2(0,T; H^1(D)^d)$. 
\end{remark}
Given that physically admissible solutions must respect the energy balance, let us introduce the notion of \textit{"admissible measure-valued solution"}.
\begin{definition}
[Admissible measure-valued solution]\label{Def-Add-measureVS}
Let $u_0\in V$ and $f\in L^2(D)^d.$ 
A quadruple $\left(
u,\mu,\lambda,\mu^\infty
\right)$
is called a \textit{admissible measure-valued solution} to
\eqref{sec-grade-form2-M} if it is  \textit{measure-valued solution} to
\eqref{sec-grade-form2-M} in the sense of \autoref{Def-MeasureVS} and
 satisfies the  energy inequality of the measure-valued solution for almost every time $t\in [0,T]:$ 
\begin{align}\label{energy-inequlity-DEF}
    &\dfrac{1}{2}\left( \|u(t)\|_{L^2}^2 + \alpha \int_D\left\langle
\mu_{t,x},\vert \cdot \vert^2\right\rangle
\,dx+\alpha \lambda_t(D) \right)+      \nu  \int_0^t [\int_D\left\langle
\mu_{s,x},\vert \cdot \vert^2\right\rangle
\,dx+ \lambda_s(D) ] ds   \\&\le \dfrac{1}{2}\left( \|u_0\|_{L^2}^2 + \alpha \|\nabla u_0\|_{L^2}^2\right) +\int_0^t \int_D f\cdot u \,dx\,dt, \notag\end{align}
 where
$\lambda=\lambda_t(dx)\otimes dt$
denotes the disintegration of the concentration measure with respect
to Lebesgue measure $dt$.
\end{definition}
\subsection{Existence and uniqueness for \eqref{sec-grade-form2-M} with $H^1$-initial data}

\begin{theorem}\label{THM-exis}
Assume that $u_0\in V$ and $f\in L^2(D)^d.$   There exists at least one \textit{admissible measure-valued solution} to \eqref{sec-grade-form2-M} in the sense of \autoref{Def-Add-measureVS}.
\end{theorem}
\begin{proof}
    See \autoref{sec-proof-th1}.
\end{proof}
\begin{theorem}\label{theorem-WSprinciple}
    Assume that $v\in C([0,T];H^3(D)^d\cap V)$  is  a solution to \eqref{sec-grade-form2-M} corresponding to the data $(v_0,f)$ satisfying $   \Vert v\Vert_{L^\infty(0,T;H^3(D)^d)}<+\infty$ and let $(u,\mu,\lambda,\mu^\infty)$ be any admissible measure-valued solution, in the sense of \autoref{Def-Add-measureVS}, corresponding to the same data. Then  
    \begin{align}\label{Nocancelation}
        v=u, \quad  \mu_{t,x}=\delta_{\nabla u(t,x)} \text{ a.e. } (t,x) \text{ and }
  \lambda\equiv 0.  \end{align}
\end{theorem}
\begin{proof}
    See \autoref{Section-WSUniquness}.
\end{proof}
\begin{remark}\label{rmq-exit-alpha-Euler}
    It worth  noticing that \autoref{THM-exis}  and   \autoref{theorem-WSprinciple} above remain valid for $\nu=0$; they guarantee the existence of measure-valued admissible solutions that satisfy the weak-strong uniqueness principle for the Euler-$\alpha$ model.
\end{remark}
Let us make some example where the $v$ in \autoref{theorem-WSprinciple} exists and therfore \eqref{Nocancelation}  holds. For that,  we recall the following  spaces :
\begin{align*}
    V^\alpha=\{v\in V; \quad \alpha \operatorname{curl } \Delta v\in L^2(D)^d  \} \text{ and } H(\operatorname{curl}, D)=\{f\in L^2(D)^d; \quad  \operatorname{curl } f\in L^2(D)^d  \}.
\end{align*}
Thanks to \cite{Cioranescu1997weak,cioranescu2016book},
we have the following result.
\begin{theorem}\label{exis-loc-3D}(3D case, see \cite[Thm. 5.2.14 $\&$ 5.2.19]{cioranescu2016book}) Let $d=3$ and $D$ is  simply connected domain, $f\in L^2(0,T;H(\operatorname{curl}, D))$ and $u_0\in V^\alpha$. 
\begin{itemize}
    \item There exists a time $T^*$ with $0<T^*<T$ and  
\begin{align*}
    (u,p)\in L^\infty(0,T^*; V^\alpha)\times L^2(D\times]0,T^*[), \quad u^\prime \in L^2(0,T^*; H^1(D)^3)
\end{align*}
a unique solution of
\begin{equation}\label{weak-form-second}
\left\{
\begin{aligned}
&(\partial_t u,v) + \alpha(\nabla \partial_t u,\nabla v)
+ \nu(\nabla u,\nabla v)
+ (\operatorname{curl}(u-\alpha\Delta u) \times u,v)
- (p,\operatorname{div}v)
= (f,v)\\
&u(0) = u_{0} \quad \text{in } D, \quad    \forall v \in H_0^1(\Omega)^3. 
\end{aligned}
\right.
\end{equation}
\item Assume moreover that there exists $\theta$ in $]0, 1[$ such that
\begin{align}
\norm{u_{0}}_{V^\alpha}^2 + \frac{1}{\nu} \left( S^2 \norm{f}_{L^2(D\times ]0,T[)}^2 +  \frac{\alpha^3}{\alpha + S^2} \norm{\curl f}_{L^2(D \times ]0,T[)}^2 \right) &<  \frac{\theta}{\alpha + S^2} \frac{\nu^2}{8 \, \gamma^2}, \label{small-data-1}\\
\norm{\curl(u_{0} - \alpha \, \Delta u_{0})}_{2}^2 &< (1 - \theta) \left( \frac{\nu}{2 \, \alpha \, \gamma} \right)^2,\label{small-data-2}
\end{align}
where $S$ and $\gamma$ satisfying $\Vert v\Vert_2 \leq S\Vert v\Vert_{H^1}$ for any $v\in H^1_0(D)$ and 
\begin{align*}
     & \forall v\in V^\alpha: \quad \Vert v\Vert_{C^{1,\sigma}(\overline{D})} \leq \gamma\Vert \operatorname{curl}( v-\alpha \Delta v)\Vert_{2} \text{ for some } \sigma>0.
\end{align*}
Then $(u,p)$ exists on $[0,T]$, satisfies  \eqref{weak-form-second} and $\norm{\curl(u - \alpha \, \Delta u)(t)}_{L^2(D)} \leq \frac{\nu}{2 \, \alpha \, \gamma}$ for any $t \in [0, T].$
\end{itemize}
\end{theorem}
From \cite{CioranescuOuazar1984b}, we recall
\begin{theorem}\label{exitence-glob-2D}(2D case)
Let $d=2,$ $f\in L^2(0,T;H(\operatorname{curl}, D))$ and $u_0\in V^\alpha$. Then, there exists a unique  $    (u,p)\in L^\infty(0,T; V^\alpha)\times L^2(D\times]0,T[)$ solution to \eqref{sec-grade-form2}, satisfying \eqref{weak-form-second}.
\end{theorem}
As a consequence of \autoref{theorem-WSprinciple}, \autoref{exis-loc-3D} and \autoref{exitence-glob-2D}, we have the following result.
\begin{corollary}(Cancelation of oscillations and concentrations)\label{cor-cancelations}
Let $f\in L^2(0,T;H(\operatorname{curl}, D))$ and $u_0\in V^\alpha$. The following holds:
\begin{enumerate}
    \item If $d=2$ then  $u=\mathcal{U}, \quad \mu_{t,x}=\delta_{\nabla \mathcal{U}(t,x)} \text{ a.e. } (t,x) \text{ and }
  \lambda\equiv 0, $ where  $\mathcal{U}$ is the unique solution to \eqref{sec-grade-form2-M} satisfying \eqref{weak-form-second} ( $\mathcal{U}$ is also a $H^1$-weak solution in the sense of \autoref{weak-solution-def}).
  \item If $d=3$ and $(f,u_0)$ satisfies  \eqref{small-data-1}-\eqref{small-data-2} then the same conclusion as (1)  above holds.
\end{enumerate}
\end{corollary}
\subsection{Convergence of \eqref{sec-grade-form2-M} to  Navier-Stokes equations} First, let us recall the following.
\begin{definition}\label{Def-weak-sol-NS}
Let $\nu>0.$ Given $\mathbf{u}_0 \in H$ and  $f\in L^2(D)^d,$ we say that $u$ is a "weak solution of finite energy" to the incompressible Navier-Stokes equations \eqref{eq:NS} with
homogeneous Dirichlet boundary conditions on $[0,T]$ if and only if:
\begin{enumerate}
    \item  Regularity and weak continuity:
    $
        u \in L^\infty(0,T; H) \cap L^2(0,T; V) \cap C(0,T; H_w).
    $
    \item  Weak momentum formulation: $u$ satisfies    $\displaystyle\lim_{t\to 0}   u(t)=\mathbf{u}_0 \text{ weakly in } H$   and \begin{align*}
&\langle
\partial_t u,\varphi\rangle_{V^*,V}
-\int_{D}
(u\otimes u):\nabla\varphi\,dx
+\nu
\int_{D} \nabla u:\nabla\varphi\,dx=
\int_D f\cdot\varphi \,dx \text{ for all } \varphi\in V.
\end{align*}
\item   The energy inequality
    \[
        \frac{1}{2}\norm{u(t)}_{2}^2 + \nu \int_0^t \norm{\nabla u(\tau)}_{2}^2 \, d\tau \le \frac{1}{2}\norm{\mathbf{u}_0}_{2}^2 + \int_0^t \int_Df(\tau)\cdot u(\tau) \,dx \,d\tau
    \]
    holds for all $t \in [0, T]$.
\end{enumerate}
 \end{definition}
We have the following classical result (see \textit{e.g.} \cite{Leray1934} and   \cite[Ch. 3]{Temam2001navier}).
 \begin{theorem}\label{Leray-theorm}
 Let $T > 0$, and let $\nu > 0$. Assume $\mathbf{u}_0 \in H$ and $f \in L^2(0,T; L^2(D)^d)$. 
Then there exists at least one weak solution of finite energy $u$ on $[0,T]$. Moreover, $u$ satisfies the global energy bound
\[
    \sup_{t \in [0,T]} \norm{u(t)}_{2}^2 + \nu \int_0^T \norm{\nabla u(\tau)}_{2}^2 \, d\tau \le C \left( \norm{\mathbf{u}_0}_{2}^2 + \frac{1}{\nu} \int_0^T \norm{f(\tau)}_{2}^2 \, d\tau \right),
\]
for a constant $C > 0$ depending only on the domain $D$ (\textit{via} the Poincar\'e constant).
In addition, in dimension $d = 2$ we have  $u\in C([0,T]; H)$  and  uniqueness holds.
\end{theorem}

We prove the following theorem.
\begin{theorem}\label{THM-cv-to-NS}
Let $\nu>0, \mathbf{u}_0 \in H$ and  $f\in L^2(D)^d.$
Let $\alpha>0$ and  $(u_\alpha, \mu_\alpha,\lambda_\alpha,\mu^\infty_\alpha)$ be an \textit{admissible measure-valued solution} to \eqref{sec-grade-form2-M} in the sense of \autoref{Def-Add-measureVS}, with initial data $u_0^\alpha$.     There exists a subsequence of $(u_\alpha)_\alpha$ (denoted by the same way)  and $u\in  L^\infty(0, T; H) \cap L^2(0,T;V)$, weak solution of finite energy  to Navier-Stokes equations \eqref{eq:NS} in the sense of  \autoref{Def-weak-sol-NS} such that
\begin{align*}
  u_\alpha  \text{ converges strongly to } u  \text{ in } L^2(0,T;H) \text{ and } u_\alpha\xrightharpoonup{\quad}  u \text{ weakly in } L^2(0, T; V), \text{ as } \alpha \to 0.
\end{align*}
Moreover,  $u$ is unique if $d=2$ and the whole sequence $(u_\alpha)_\alpha$ converges to $u.$
 \end{theorem}
\begin{proof}
   It is consequence of  \autoref{Lem-cv-weak-Step1} and the uniqueness of limit if $d=2.$
\end{proof}

\subsection{Convergence of \eqref{sec-grade-form2-M} to   Euler equations}
Consider the following two regimes:
\begin{align}
  & \nu \leq \alpha^b \text{ for some } b>0 \text{ as }  \alpha \downarrow 0\text{ and }
  \displaystyle\lim_{\alpha \to 0} \dfrac{\alpha}{\nu}=0,\tag{Regime-A}\label{assumption-link-viscosity-elastic}\\
   &\displaystyle\lim_{\nu \to 0} \dfrac{\alpha}{\nu}=0
\tag{Regime-B} \label{assumption-link-viscosity-elastic-2}.
\end{align}
In particular,  \textbf{(REG2)} in  \autoref{subsection-limits-result} is particular case of     \eqref{assumption-link-viscosity-elastic}, where  a boundary-layer dissipation criterion is necessary and sufficient for  strong convergence, as  $\alpha\downarrow 0$, in the space $C(0,T;L^2(D)^2).$ Moreover, \eqref{assumption-link-viscosity-elastic-2} holds if $\alpha \leq \nu^{c} \ll \nu \text{ for some } c\in ]1,\infty[, \text{ as } \nu\downarrow 0$, and  \textbf{(REG3)} is a particular case of it.
\begin{remark}
The interpretation  for \eqref{assumption-link-viscosity-elastic} and \eqref{assumption-link-viscosity-elastic-2} is that the elastic parameter $\alpha$ goes to zero faster  than the viscosity $\nu$ \textit{i.e.} $\alpha \ll \nu$.  
    If the inverse holds \textit{i.e.} $\nu \ll \alpha$ or $\nu$ and $\alpha$ are of same size, we know only  that the term
    \begin{align*}
 \mathcal{Y}_{\alpha,\nu}=   \alpha
\left\langle
\mu_{\alpha,\nu},
A^TA-AA^T
\right\rangle
dx\,dt
+\alpha
\left\langle
\mu^\infty_{\alpha,\nu},
\theta^T\theta-\theta\theta^T
\right\rangle
\,d\lambda_{\alpha,\nu}
\end{align*}
is uniformly bounded with respect to $\alpha$ and $\nu$ in the space of Radon measures, it thus converges toward a certain limit, in the sense of Radon measures, and it is not clear to show that this limit is zero  without additional assumptions. This will be the subject of further investigations.
\end{remark}

Now, it is convenient to recall the following.
\begin{definition}[admissible measure-valued solution]\label{DEf-mVS-EULER}
Let $v_0 \in H$, an admissible measure-valued solution of the incompressible Euler
equations with initial data $v_0$ and force $f$ is a triple $(\nu,\lambda,\nu^\infty)$  satisfying the following:
\begin{align*}
    \nu \in
L^\infty_w\bigl(Q_T;\mathcal{P}(\mathbb{R}^{d})\bigr),\quad 
\lambda \in \mathcal{M}^+(\overline{Q_T}), \quad
\nu^\infty \in
L^\infty_w\bigl(
\overline{Q_T},\lambda;
\mathcal{P}(\mathbb{S}^{d-1})
\bigr).
\end{align*}

\begin{enumerate}
    \item  $ \operatorname{div} \langle \nu_{x,t},\xi\rangle=0$
    in the sense of distributions, where
    $
    \langle \nu_{x,t},\xi\rangle
    :=\int_{\mathbb{R}^n}\xi\,d\nu_{x,t}(\xi).
    $
    \item 
    For every nonnegative
    $\varphi\in C_c(D)$ and
    $\chi\in C_c(]0,T[)$,
    \begin{align}
    &\int_0^T\int_{D}
    \varphi(x)\chi(t)
    \langle\nu_{x,t},|\xi|^2\rangle\,dx\,dt+
    \int_0^\infty\int_{D}
    \varphi(x)\chi(t)\,d\lambda(x,t)
    \leq 2\mathbf{M}
    \|\varphi\|_{\infty}
    \|\chi\|_{1}.
    \end{align}
    \item For every divergence-free test function
    $\phi\in C_c^\infty([0,T)\times D)^d$, one has
    \begin{align*}
    &\int_0^T\int_{D}
    \partial_t\phi\cdot
    \langle\nu,\xi\rangle\,dx\,dt
+\int_0^T\int_{D}
    \nabla\phi:
    \langle\nu,\xi\otimes\xi\rangle\,dx\,dt
    +\int_0^T\int_{D}
    \nabla\phi:
    \langle\nu^\infty,
    \theta\otimes\theta\rangle\,d\lambda(x,t)
    \nonumber\\
    &=-\int_{D}
    \phi(x,0)\cdot v_0(x)\,dx-
\int_0^T
\int_D f\cdot\varphi \,dx\,dt.
    \end{align*}
\end{enumerate}
\end{definition}
We recall the following classical result (see \textit{e.g.} \cite{Diperna1987,Diperna1987-3D} and \cite{Brenier2011weak}).
\begin{theorem}
    Let $v_0 \in H$ and $ f \in L^2(0,T; L^2(D)^d),$  there exists at least one admissible measure-valued solution of the Euler equations in the sense of \autoref{DEf-mVS-EULER}.
\end{theorem}
We prove the following result.
  \begin{theorem}\label{THm-cv-to-Euler} 
    Let $\nu,\alpha>0, \mathbf{u}_0 \in H$ and  $f\in L^2(D)^d.$ 
Let   $$ \mathbf{u}_{\alpha,\nu}=(u_{\alpha,\nu}, \mu_{\alpha,\nu},\lambda_{\alpha,\nu},\mu^\infty_{\alpha,\nu})$$
be an \textit{admissible measure-valued solution} to \eqref{sec-grade-form2-M} in the sense of \autoref{Def-Add-measureVS}, with initial data $u_0^\alpha$ and force $f$.
Assume either \eqref{assumption-link-viscosity-elastic} or \eqref{assumption-link-viscosity-elastic-2} hold. Then, there exists a subsequence of $(\mathbf{u}_{\alpha,\nu})_{\alpha,\nu}$ (denoted by the same way)  and a   \textit{generalised Young measure} $(\sigma,\mathbf{m},\sigma^\infty)$, an admissible measure-valued solution of the incompressible Euler
equations with  initial data $\mathbf{u}_0$ and force $f$, in the sense of  \autoref{DEf-mVS-EULER}, such that
\begin{align}\label{cv-Yg-1-Euler-THM}
    \mathbf{g}(u_{\alpha,\nu}) \,dx\,dt \stackrel{*}{\rightharpoonup}
\left\langle
\sigma,
\mathbf{g}
\right\rangle
\,dx\,dt
+
\left\langle
\sigma^\infty,
\mathbf{g}^\infty
\right\rangle\,\mathbf{m}, \text{      in the sense of measures,}  
\end{align}
 for any  $\mathbf{g}\in \mathcal{F}_2(Q_T).$
    \end{theorem}
  \begin{proof}
      See \autoref{sec-cv-Euler}.
  \end{proof}

\section{Admissible measure-valued solution to \eqref{sec-grade-form2-M} (proof of \autoref{THM-exis})}\label{Sec:existenceMVS}
Our aim is to prove the existence of an \textit{admissible measure-valued solution} to \eqref{sec-grade-form2-M}, as stated in \autoref{THM-exis}. The proof proceeds in several steps. First, we introduce a regularized version of \eqref{sec-grade-form2-M}. We then establish uniform estimates, independent of the regularization parameter $\varepsilon$, in appropriate function spaces. Finally, we pass to the limit as $\varepsilon\to 0$ and establish \autoref{THM-exis}.

\subsection{Regularized second grade fluid equations}
Let $\mathcal{A}=-\mathbb{P}\Delta$ be the Stokes operator. Recall that $D(\mathcal{A})=H^2(D)^d\cap V$ and let us introduce the following space:
\begin{align*}
\mathcal{W}^s=\{ u\in V\cap H^s(D)^d:  \mathcal{A}u\vert_{\partial D}=0\},\quad s\geq 3.
\end{align*}

Now, 
let $(f_\varepsilon)_\varepsilon\subset C^\infty(D)^d$ such that $f_\varepsilon$ converges to $f$ in $L^2(D)^d$  and $(u_0^\varepsilon)_\varepsilon \subset \mathcal{W}^4$ such that  $u_0^\varepsilon$ converges to $u_0$ in $V$ (recall that  $\mathcal{W}^4$ is dense in $V$ thanks to  \cite[Lemma 2.1.]{Coutand2002global}). Next, 
let $\varepsilon>0$ and consider the following approximate problem:
\begin{equation}\label{SG-regularized}\tag{SGE-reg}
\left\{
\begin{aligned}
&\partial_t v_\varepsilon -\nu \Delta u_\varepsilon+ (u_\varepsilon \cdot \nabla)v_\varepsilon + (\nabla u_\varepsilon)^T v_\varepsilon + \nabla P_\varepsilon =\varepsilon (I-\alpha\Delta) \mathcal{A}u_\varepsilon+f_\varepsilon \text{ in } D\times]0,T[,\\
&\divg u_\varepsilon = 0,\quad v_\varepsilon=u_\varepsilon - \alpha \Delta u_\varepsilon\text{ in } D\times]0,T[,\\
&u_\varepsilon\vert_{t=0} = u_0^\varepsilon \text{ in } D,\\
&u_\varepsilon\vert_{\partial D}= Au_\varepsilon\vert_{\partial D}=0.
\end{aligned}
\right.
\end{equation}

Notice that \eqref{SG-regularized} is similar to the system LANS-2 ( see equation (5.5) from \cite{Marsden2001global}) and the only difference is the term $\nu \Delta u_\varepsilon,$ which is of  lower order. Therefore,  
by cosmetic changes of \cite[Theorem 5.2]{Marsden2001global}, we infer the following result.
\begin{theorem}\label{THm1-app}
 Let $\varepsilon>0,$  there exists a unique solution $u_\varepsilon \in C([0,\infty);\mathcal{W}^4) \cap C^\infty((0,+\infty)\times D)$   to \eqref{SG-regularized}. 
\end{theorem}

\subsection{Uniform estimates with respect to $\varepsilon$}
\subsubsection{The first energy estimate}
Let $\varepsilon\in (0,1).$
After taking the $L^2$-scalar product of  \eqref{SG-regularized} with $u_\varepsilon$, we get
\begin{equation}\label{eq:tested_system}
    \left( \partial_t v_\varepsilon, u_\varepsilon \right) - \nu \left( \Delta u_\varepsilon, u_\varepsilon \right) + \left( (u_\varepsilon \cdot \nabla)v_\varepsilon + (\nabla u_\varepsilon)^T v_\varepsilon, u_\varepsilon \right) = \varepsilon \left( (I-\alpha\Delta) \mathcal{A}u_\varepsilon, u_\varepsilon \right) + ( f_\varepsilon, u_\varepsilon ).
\end{equation}
Since  $v_\varepsilon = u_\varepsilon - \alpha \Delta u_\varepsilon$ and  $u_\varepsilon\vert_{\partial D}= 0$, we get\begin{align*}
      \left( \partial_t v_\varepsilon, u_\varepsilon \right) = \frac{1}{2} \frac{d}{dt} \left( \|u_\varepsilon\|_{L^2}^2 + \alpha \|\nabla u_\varepsilon\|_{L^2}^2 \right).
\end{align*}
Next, integrating by parts once yields $
        -\nu \left( \Delta u_\varepsilon, u_\varepsilon \right) = \nu \|\nabla u_\varepsilon\|_{L^2}^2.$ A  geometric cancelation due to the incompressibility constraint $\divg u=0$
        gives
    \begin{equation*}
        \left( (u_\varepsilon \cdot \nabla)v_\varepsilon + (\nabla u_\varepsilon)^T v_\varepsilon, u_\varepsilon \right) = 0.
    \end{equation*}
By using that  $u_\varepsilon\vert_{\partial D}= \mathcal{A}u_\varepsilon\vert_{\partial D}=0$  and   $\divg u_\varepsilon = 0$,   an integrating by parts yields 
    $$ -\varepsilon \left( (I-\alpha\Delta) \mathcal{A}u_\varepsilon, u_\varepsilon \right) = \varepsilon \|\nabla u_\varepsilon\|_{L^2}^2 + \varepsilon \alpha \|\mathcal{A} u_\varepsilon\|_{L^2}^2.$$
    Hence, we have
    \begin{equation}\label{eq:energy_identity}
    \frac{1}{2} \frac{d}{dt} \left( \|u_\varepsilon\|_{L^2}^2 + \alpha \|\nabla u_\varepsilon\|_{L^2}^2 \right) + (\nu + \varepsilon) \|\nabla u_\varepsilon\|_{L^2}^2 + \varepsilon \alpha \|\mathcal{A} u_\varepsilon\|_{L^2}^2 =  ( f_\varepsilon, u_\varepsilon).
\end{equation}
    Finally, since   $f_\varepsilon$ converges to $f$ in $L^2(D)^d$ we get
\begin{align*}
    |( f_\varepsilon, u_\varepsilon)| & \le \|f_\varepsilon\|_{L^2}  \|u_\varepsilon\|_{L^2}  \leq \dfrac{1}{2} \|f\|_{L^2}^2+\dfrac{1}{2}  \|u_\varepsilon\|_{L^2}^2.
\end{align*}
Substituting  into \eqref{eq:tested_system} provides the following energy inequality:
\begin{equation}\label{eq:energy_identity-2}
    \frac{1}{2} \frac{d}{dt} \left( \|u_\varepsilon\|_{L^2}^2 + \alpha \|\nabla u_\varepsilon\|_{L^2}^2 \right) + (\nu + \varepsilon) \|\nabla u_\varepsilon\|_{L^2}^2 + \varepsilon \alpha \|\mathcal{A} u_\varepsilon\|_{L^2}^2 \leq  \dfrac{1}{2} \|f\|_{L^2}^2+\dfrac{1}{2}  \|u_\varepsilon\|_{L^2}^2. 
\end{equation}
Applying the integral form of Grönwall's inequality over the interval $[0, T]$ yields:
\begin{equation*}
    \left( \|u_\varepsilon(t)\|_{L^2}^2 + \alpha \|\nabla u_\varepsilon(t)\|_{L^2}^2 \right) \le \left( \|u_0\|_{L^2}^2 + \alpha \|\nabla u_0\|_{L^2}^2 +t \|f\|_{2}^2 \right) \exp\left(  t \right).
\end{equation*}
Consequently,  for any $t\in [0,T]$
\begin{align*}
    &\left( \|u_\varepsilon(t)\|_{L^2}^2 + \alpha \|\nabla u_\varepsilon(t)\|_{L^2}^2 \right)+ 2 (\nu + \varepsilon) \int_0^t\|\nabla u_\varepsilon\|_{L^2}^2 ds  + 2\varepsilon \alpha \int_0^t\|\mathcal{A} u_\varepsilon\|_{L^2}^2 ds \\ &\le \left( \|u_0\|_{L^2}^2 + \alpha \|\nabla u_0\|_{L^2}^2 +\int_0^t \|f\|_{2}^2 \, ds\right) \exp\left(  t \right)\leq (\|u_0\|_{V}^2+t\|f\|_{2}^2)\exp\left(  t \right).
\end{align*}
Since $u_0 \in V$ and $f \in L^2(D)^d$, the right-hand side is bounded by a constant $    \mathcal{C}$ given by  
\begin{align}\label{cons-bound-energy}
\mathcal{C}^2=\left( \|u_0\|_{L^2}^2 + \alpha \|\nabla u_0\|_{L^2}^2 +\int_0^T \|f\|_{2}^2 \, ds\right) \exp\left(  T \right),
\end{align}
that depends solely on the initial data, forcing profile, and parameters ($\alpha,  T$),  independent of the parameter $\varepsilon$. Consequently, we get  the uniform bounds:
\begin{align}
    &\norm{u_\varepsilon}_{C(0,T;V)}
    \leq \mathcal{C}
 \text{ and } 
    \sqrt{\varepsilon}\,
    \norm{\mathcal{A} u_\varepsilon}_{L^2(0,T;L^2(D)^d)}
    \leq \mathcal{C}/\sqrt{2\alpha}.
    \label{eq:sqrt-eps-laplacian}
\end{align}
\subsubsection*{The second estimate (time derivative bound)}

Consider the generalized Stokes problem
\begin{equation}
\begin{cases}
v-\alpha\Delta v+\nabla p = g \phantom{x} \text{in} \phantom{x} D,\\
\text{div }v=0 \phantom{x} \text{in} \phantom{x} D,\\
v= 0 \text{ on } \partial D.
\label{Stokes1}
\end{cases}
\end{equation}

Classical results  (see \textit{e.g.} \cite[Proposition 2.2. p. 33]{Temam2001navier}) ensure the following result:    
\begin{proposition}\label{Prop-regu-Stokes}
    Let $D$ of class $C^r, r=\max(m+2,2),$ $m$ is positive integer or $m=0$. Let  $g\in H^m(D)^d$ ($L^2(D)^d$ if $m=0$), and  $(v,p)$ be the unique solution  to \eqref{Stokes1}. Then, there exists $C_{Stokes}=C(\alpha,m,D)$ such that
    \begin{align}
        \Vert v\Vert_{H^{m+2}}+        \Vert p\Vert_{H^{m+1}} \leq C_{Stokes}\Vert g \Vert_{H^m}.
    \end{align}
\end{proposition}

By using \eqref{SG-regularized}, we write
\begin{align}    \label{time-der-est}
      &\partial_t v_\varepsilon = \nu \Delta u_\varepsilon + \varepsilon (I-\alpha\Delta) \mathcal{A}u_\varepsilon - (u_\varepsilon \cdot \nabla)v_\varepsilon - (\nabla u_\varepsilon)^T v_\varepsilon + f_\varepsilon-\nabla P_\varepsilon.
\end{align}
Now, let $\varphi\in H^1_0(D)^d$ and $\widetilde{\varphi}$  be the  unique solution to \eqref{Stokes1} with $g=\varphi.$ Next, taking the $L^2$-scalar product of \eqref{time-der-est} with $\widetilde{\varphi}$ yields
\begin{equation}\label{time-der-est-1}
    (\partial_t v_\varepsilon,\widetilde{\varphi}) =\left( \nu \Delta u_\varepsilon + \varepsilon (I-\alpha\Delta) \mathcal{A}u_\varepsilon - (u_\varepsilon \cdot \nabla)v_\varepsilon - (\nabla u_\varepsilon)^T v_\varepsilon + f_\varepsilon,\widetilde{\varphi} \right).
\end{equation}
Concerning the left hand side, since $u_\varepsilon\in V$ we have
\begin{align}\label{time-from-u-to-v}
    (\partial_t v_\varepsilon,\widetilde{\varphi})=(\partial_t u_\varepsilon,\widetilde{\varphi}-\alpha\Delta \widetilde{\varphi})=(\partial_t u_\varepsilon,\varphi).
\end{align}
Next, let us estimate the right hand side of \eqref{time-der-est}. After integration by parts, using boundary conditions and \autoref{Prop-regu-Stokes}, we obtain
\begin{align*}
    \left( \nu \Delta u_\varepsilon + \varepsilon (I-\alpha\Delta) \mathcal{A}u_\varepsilon, \widetilde{\varphi}\right)&=\nu\Vert \nabla u_\varepsilon\Vert_2 \Vert \nabla \widetilde{\varphi}\Vert_2+\varepsilon\Vert \mathcal{A}u_\varepsilon \Vert_2\Vert \widetilde{\varphi}-\alpha\Delta \widetilde{\varphi}\Vert_2\\
    &\leq  \nu C_{Stokes}\Vert \nabla u_\varepsilon\Vert_2  \Vert  \varphi\Vert_{2}+\sqrt{\varepsilon} C_{Stokes}\Vert \mathcal{A}u_\varepsilon \Vert_2\Vert  \varphi\Vert_{2}.
\end{align*}
Moreover,  using again that since   $f_\varepsilon$ converges to $f$ in $L^2(D)^d$ and \autoref{Prop-regu-Stokes} to get
\begin{align*}
    |( f_\varepsilon, \widetilde{\varphi})| & \le \|f_\varepsilon\|_{2}  \|\widetilde{\varphi}\|_{2}  \leq   C_{Stokes} \|f\|_{2}  \|\varphi\|_{2}. 
\end{align*}
The following  term $- \left( (u_\varepsilon \cdot \nabla)v_\varepsilon +(\nabla u_\varepsilon)^T v_\varepsilon,\widetilde{\varphi} \right)$  needs a special attention.  Notice that
\begin{align}
&(u_\varepsilon \cdot \nabla)(u_\varepsilon - \alpha \Delta u_\varepsilon) + (\nabla u_\varepsilon)^T (u_\varepsilon - \alpha \Delta u_\varepsilon)\label{non-lin-relation}\\
    \notag  &=\operatorname{div} (u_\varepsilon\otimes u_\varepsilon-\alpha u_\varepsilon\cdot \nabla[\nabla u_\varepsilon]))- \alpha\operatorname{div}((\nabla u_\varepsilon)^T\nabla u_\varepsilon-\nabla u_\varepsilon (\nabla u_\varepsilon)^T)\\&\qquad+\nabla\left( \frac{1}{2}|u_\varepsilon|^2 + \frac{\alpha}{2} |\nabla u_\varepsilon|^2\right). \notag
\end{align}
Since $ (\nabla\left( \frac{1}{2}|u_\varepsilon|^2 + \frac{\alpha}{2} |\nabla u_\varepsilon|^2\right),\widetilde{\varphi} )=0$ due to $ \widetilde{\varphi}\in V$, we get
\begin{align*}
    &\left( (u_\varepsilon \cdot \nabla)v_\varepsilon +(\nabla u_\varepsilon)^T v_\varepsilon,\widetilde{\varphi} \right)\\&=      \left(\operatorname{div} (u_\varepsilon\otimes u_\varepsilon-\alpha u_\varepsilon\cdot \nabla[\nabla u_\varepsilon]))- \alpha\operatorname{div}((\nabla u_\varepsilon)^T\nabla u_\varepsilon-\nabla u_\varepsilon (\nabla u_\varepsilon)^T) ,\widetilde{\varphi} \right).
\end{align*}
We integrate by parts to get
\begin{align*}
        &-\left( (u_\varepsilon \cdot \nabla)v_\varepsilon +(\nabla u_\varepsilon)^T v_\varepsilon,\widetilde{\varphi} \right)\\
        &=\int_{D}
(u_\varepsilon\otimes u_\varepsilon):\nabla\widetilde{\varphi}\,dx
+\alpha
\sum_{i,j,k=1}^{d}
\int_{D}
u_{k,\varepsilon}\,\partial_j u_{i,\varepsilon}\,
\partial_k\partial_j\widetilde{\varphi}_i\,dx
\\
&\quad
-\alpha
\int_D ((\nabla u_\varepsilon)^T\nabla u_\varepsilon-\nabla u_\varepsilon (\nabla u_\varepsilon)^T):\nabla\widetilde{\varphi}\,dx.
\end{align*}
After using Hölder's inequality, we get
\begin{align*}
    &\vert \left( (u_\varepsilon \cdot \nabla)v_\varepsilon +(\nabla u_\varepsilon)^T v_\varepsilon,\widetilde{\varphi} \right)\vert \\&\leq \Vert u_\varepsilon\Vert_4^2\Vert\nabla\widetilde{\varphi} \Vert_2   
+\alpha
\sum_{i,j,k=1}^{d} \Vert u_{k,\varepsilon}\Vert_4\Vert  \partial_j u_{i,\varepsilon}\Vert_2\Vert\partial_k\partial_j\widetilde{\varphi}_i \Vert_4
+2\alpha \Vert\nabla u_\varepsilon \Vert_2^2\Vert \nabla\widetilde{\varphi}\Vert_\infty\\
&\leq \Vert u_\varepsilon\Vert_4^2\Vert\nabla\widetilde{\varphi} \Vert_2   
+\alpha C(d)\Vert u_{\varepsilon}\Vert_4\Vert  \nabla u_{\varepsilon}\Vert_2\Vert D^2\widetilde{\varphi} \Vert_4
+2\alpha \Vert\nabla u_\varepsilon \Vert_2^2\Vert \nabla\widetilde{\varphi}\Vert_\infty,
\end{align*}
where $C(d)>0$ depending only on the space dimension $d.$
Recall that $ V \hookrightarrow L^4(D)^d$ and  $H^3(D)^d \hookrightarrow W^{1,\infty}(D)^d \cap W^{2,4}(D)^d, d=2,3. $ Therefore, we infer
\begin{align*}
     &\vert \left( (u_\varepsilon \cdot \nabla)v_\varepsilon +(\nabla u_\varepsilon)^T v_\varepsilon,\widetilde{\varphi} \right)\vert \\&\leq C_V\Vert u_\varepsilon\Vert_V^2\Vert\nabla\widetilde{\varphi} \Vert_2   
+\alpha C(d)C_V \Vert u_{\varepsilon}\Vert_V^2\Vert D^2\widetilde{\varphi} \Vert_4
+2\alpha \Vert\nabla u_\varepsilon \Vert_2^2\Vert \nabla\widetilde{\varphi}\Vert_\infty\\
&\leq  \mathbf{C}_* \Vert u_\varepsilon\Vert_V^2\Vert\widetilde{\varphi} \Vert_{H^3},
\end{align*}
where $C_V>0$ is related to $V \hookrightarrow L^4(D)^d$ and $\mathbf{C}_*>0$ (independent of $\varepsilon$) depends only on $C_V, \alpha, d$ and the embedding  $H^3(D)^d \hookrightarrow W^{1,\infty}(D)^d \cap W^{2,4}(D)^d, d=2,3. $ By using \autoref{Prop-regu-Stokes}, we deduce
\begin{align*}
    \vert \left( (u_\varepsilon \cdot \nabla)v_\varepsilon +(\nabla u_\varepsilon)^T v_\varepsilon,\widetilde{\varphi} \right)\vert \leq  \mathbf{C}_*  C_{Stokes}\Vert u_\varepsilon\Vert_V^2\Vert \varphi \Vert_{H^1}. 
\end{align*}
Finally, gathering the previous estimates we get
\begin{align}\label{eq-time-2}
\notag\vert(\partial_t u_\varepsilon,\varphi)\vert &\leq   C_{Stokes} \big(  \nu\Vert \nabla u_\varepsilon\Vert_2  \Vert  \varphi\Vert_{2}+\sqrt{\varepsilon} \Vert \mathcal{A}u_\varepsilon \Vert_2\Vert  \varphi\Vert_{2}+   \|f\|_{2}  \|\varphi\|_{2}+\mathbf{C}_*  \Vert u_\varepsilon\Vert_V^2\Vert \varphi \Vert_{H^1}\big)\\
&\leq  C_{Stokes} \big(  \nu\Vert \nabla u_\varepsilon\Vert_2 +\sqrt{\varepsilon} \Vert \mathcal{A}u_\varepsilon \Vert_2+   \|f\|_{2}  +\mathbf{C}_*  \Vert u_\varepsilon\Vert_V^2\big)\Vert \varphi \Vert_{H^1}.
\end{align}
Thus, \eqref{eq-time-2} combined with   \eqref{eq:sqrt-eps-laplacian} give
\begin{align}\label{bound-time-der}
(\partial_tu_\varepsilon)_\varepsilon \text{ is uniformly bounded in } L^2(0,T;\mathbf{H}^{-1}(D)),  
\end{align}
where $\mathbf{H}^{-1}(D)$ denotes the dual space of 
$H^1_0(D)^d.$
\subsection{Passage to the limit as $\varepsilon\downarrow 0$}
\begin{lemma}\label{Lem-cv-weak-Step1}
    There exists a subsequence of $(u_\varepsilon)_\varepsilon$ (denoted by the same way)  and $u\in  L^\infty(0, T; V)$ such that:
\begin{alignat}{2}
 \label{cv-weak-1}   u_\varepsilon &\xrightharpoonup{\quad} u &&\quad \text{weakly-* in } L^\infty(0, T; V),\\
  \label{time-deri-cv}   \partial_t u_\varepsilon &\xrightharpoonup{\quad} \partial_t u &&\quad \text{weakly in } L^2(0, T; \mathbf{H}^{-1}(D)),\\
 \text{ for any } t\in [0,T]:     u_\varepsilon(t) &\xrightharpoonup{\quad} u(t) &&\quad \text{weakly in }  V,\label{cv-time}
\end{alignat}
and 
\begin{align}\label{strong-cv}
  u_\varepsilon  \text{ converges strongly to } u  \text{ in } C(0,T;H).  
\end{align}
\end{lemma}
\begin{proof}
 First, \eqref{cv-weak-1} and \eqref{time-deri-cv} are consequence of   \eqref{eq:sqrt-eps-laplacian} and the Banach–Alaoglu theorem. On the other hand, 
    \eqref{eq:sqrt-eps-laplacian} ensures the boundedness of $(u_\varepsilon(t))_\varepsilon$ in $V$ for any $t\in [0,T],$ which ensures the convergence to some limit $\xi_t$ in first step by Banach–Alaoglu theorem. 
    Additionally, \eqref{cv-weak-1} and \eqref{time-deri-cv} ensure the  weak convergence of $u_\varepsilon(t)$ to $u(t)$ in $\mathbf{H}^{-1}(D)$. Since $V\hookrightarrow \mathbf{H}^{-1}(D)$, we obtain \eqref{cv-time}.\\
    
Finally, \eqref{eq:sqrt-eps-laplacian} and \eqref{bound-time-der} ensure that $(u_\varepsilon)_\varepsilon$ is bounded in the Banach space $\mathbb{X}$ where 
\begin{align*}
    \mathbb{X}=\{h:  h\in C(0,T;V); \quad\partial_t h\in  L^2(0, T;\mathbf{H}^{-1}(D))\}.
\end{align*}
Since $ V \hookrightarrow_c H \simeq H^* \hookrightarrow V^* $ where $\hookrightarrow_c$ denotes the compact embedding,  Aubin-Lions-Simon theorem  \cite[Corollary 4]{Simoncompact} ensures $(u_\varepsilon)_\varepsilon$ is relatively compact in $C(0,T;H)$. Consequently, we get 
\begin{align}\label{strong-cv-pf}
  u_\varepsilon  \text{ converges strongly to } u  \text{ in } C(0,T;H).  
\end{align}

\end{proof}

  The convergence \eqref{cv-weak-1} and \eqref{strong-cv} allow to pass to the limit in all the terms of a weak formulation of  \eqref{SG-regularized} (see \eqref{eq:weak-formulation-epsilon-Passage} below)  except the non linear term 
$
(\nabla u_\varepsilon)^T\nabla u_\varepsilon
-\nabla u_\varepsilon(\nabla u_\varepsilon)^T
$. However, \eqref{eq:sqrt-eps-laplacian} ensures that the sequence $G_\varepsilon=(\nabla u_\varepsilon)^T\nabla u_\varepsilon
-\nabla u_\varepsilon(\nabla u_\varepsilon)^T$ is bounded only in $(C(0,T;L^1(D))^{d\times d},$
and \textit{ a priori}, $G_\varepsilon$ converges  weakly-*  (up to subsequence) to some $G$ in the space 
$L^\infty_w(0, T; \mathcal{M}(\bar{D})^{d \times d}).$
The term $G_\varepsilon$ may develop oscillations and concentrations. Therefore, in order to better identify the limit $G$, we use  \textit{generalized Young measures} introduced  in the seminal works \cite{Diperna1987,Diperna1987-3D} and  the modified version \cite{Alibert1997non}.\\

As consequence of  the uniform estimate \eqref{eq:sqrt-eps-laplacian} and \autoref{Thm-fund-YM}, we get the following result.
\begin{lemma}\label{Lem-cv-YM}
There exists a subsequence (not relabeled) of  $(\nabla u_\varepsilon)_\varepsilon$ and a   \textit{generalised Young measure} $(\mu,\lambda,\mu^\infty)$ such that:
\begin{align}\label{cv-Yg-1}
    \mathbf{g}(\nabla u_\varepsilon) \,dx\,dt \stackrel{*}{\rightharpoonup}
\left\langle
\mu,
\mathbf{g}
\right\rangle
\,dx\,dt
+
\left\langle
\mu^\infty,
\mathbf{g}^\infty
\right\rangle\,\lambda, \text{      in the sense of measures,}  
\end{align}
 for any  $\mathbf{g}\in \mathcal{F}_2(Q_T).$
In particular, we have
     \begin{align}
         \left[
(\nabla u_\varepsilon)^T\nabla u_\varepsilon
-\nabla u_\varepsilon(\nabla u_\varepsilon)^T\right]\,dx\,dt  \stackrel{*}{\rightharpoonup}
\left\langle
\mu,
A^TA-AA^T
\right\rangle
\,dx\,dt
+
\left\langle
\mu^\infty,
\theta^T\theta-\theta\theta^T
\right\rangle\,\lambda
     \end{align}
     in the sense of measures. Moreover, it holds $\int_{Q_T}
\langle \mu_{t,x},|\cdot|^2\rangle\,dx\,dt < \infty.$
\end{lemma}

\subsection{Energy inequality and strong continuity of initial data}
Let $t\in ]0,T],$ integrating from $0$ to $t$ in \eqref{eq:energy_identity}, we get
  \begin{align*}
    \frac{1}{2}  \left( \|u_\varepsilon(t)\|_{L^2}^2 + \alpha \|\nabla u_\varepsilon(t)\|_{L^2}^2 \right) &+ (\nu + \varepsilon) \int_0^t\|\nabla u_\varepsilon(s)\|_{L^2}^2 ds + \varepsilon \alpha\int_0^t \|\mathcal{A} u_\varepsilon(s)\|_{L^2}^2 ds \\&=\frac{1}{2}\left( \|u_0^\varepsilon\|_{L^2}^2 + \alpha \|\nabla u_0^\varepsilon\|_{L^2}^2 \right)+\int_0^t  ( f_\varepsilon(s), u_\varepsilon(s)) ds.
\end{align*}
Discarding the non negative terms multiplied by $\varepsilon$ to obtain
 \begin{align}\label{energy-approximation-YM}
    \frac{1}{2}  \left( \|u_\varepsilon(t)\|_{L^2}^2 + \alpha \|\nabla u_\varepsilon(t)\|_{L^2}^2 \right) &+ \nu  \int_0^t\|\nabla u_\varepsilon(s)\|_{L^2}^2 ds  \\&\leq \frac{1}{2}\left( \|u_0^\varepsilon\|_{L^2}^2 + \alpha \|\nabla u_0^\varepsilon\|_{L^2}^2 \right)+\int_0^t  ( f_\varepsilon(s), u_\varepsilon(s)) ds.\notag
\end{align}
Recall that \eqref{eq:sqrt-eps-laplacian} and  $\mathbf{g}(z)=\vert z\vert^2$  in \eqref{cv-Yg-1} gives (as $\varepsilon \downarrow 0$)
    \begin{align}
        &\dfrac{\alpha}{2}\int_0^T\int_D \varphi(x)\xi(t)\vert \nabla u_\varepsilon(t,x)\vert^2 dxdt+\nu \int_0^T\int_D\varphi(x)\xi(t) (\int_0^t\vert \nabla u_\varepsilon(s,x)\vert^2 ds) dxdt\label{cv-YM-key} \\& \quad\to    \dfrac{\alpha}{2}\int_0^T\int_D \varphi(x)\xi(t)\left\langle
\mu_{t,x},\vert \cdot \vert^2
\right\rangle
\,dx\,dt
+  \dfrac{\alpha}{2}\int_0^T\int_D \varphi(x)\xi(t) d\lambda(t,x), \forall \varphi\in C_c(D), \xi \in C_c(]0,T[),\notag\\
&\qquad+\nu  \int_0^T\int_D \varphi(x)\xi(t)\int_0^t\left\langle
\mu_{s,x},\vert \cdot \vert^2
\right\rangle ds\,
\,dx\,dt
+  \nu\int_0^T\int_D \varphi(x)\xi(t) \int_0^td\lambda(s,x) dt,\notag
    \end{align}
    where we used the fact that   $\mathbf{g}^\infty(\theta)=1$ for $\theta\in \mathbb{S}^{d^2-1} $ and $\mu^\infty  \in
L^\infty_w\bigl(
\overline{Q_T},\lambda;
\mathcal{P}(\mathbb{S}^{d^2-1})).$\\

By using the  energy estimate of  the regularized sequence $(u_\varepsilon)_\varepsilon$, given by \eqref{eq:sqrt-eps-laplacian}, and \eqref{eq:energy_identity} we can prove the following.
\begin{proposition}\label{prop-pro-measure}
\begin{enumerate}
    \item 
For any $ \varphi\in C_c(D), \xi \in C_c(]0,T[),$    we have
    \begin{align}\label{eq1-pf-energy-Prop}
     \int_0^T\int_D \varphi(x)\xi(t)\left\langle
\mu_{t,x},\vert \cdot \vert^2
\right\rangle
\,dx\,dt
+  \int_0^T\int_D \varphi(x)\xi(t) d\lambda \leq  \dfrac{\mathcal{C}^2}{\alpha} \Vert \varphi\Vert_\infty\Vert \xi\Vert_1.
\end{align}
\item The gradient barycenter property: $\nabla u=\overline{\mu}:=\langle \mu, A \rangle.$
\item $\lambda$ admits the representation $$\lambda=\lambda_t(dx)\otimes dt, \quad [0,T] \to \mathcal{M}^+(\overline{D});\quad t\mapsto \lambda_t \text{ is  is a measurable function.} $$
 \end{enumerate}
\end{proposition}
\begin{proof}
From \eqref{cv-YM-key}, we have (as $\varepsilon \downarrow 0$)
    \begin{align*}
        &\int_0^T\int_D \varphi(x)\xi(t)\vert \nabla u_\varepsilon(t,x)\vert^2 dxdt \to    \int_0^T\int_D \varphi(x)\xi(t)\left\langle
\mu_{t,x},\vert \cdot \vert^2
\right\rangle
\,dx\,dt
+  \int_0^T\int_D \varphi(x)\xi(t) d\lambda, 
    \end{align*}
    for any  $\varphi\in C_c(D), \xi \in C_c(]0,T[).$
 Now, by using  \eqref{eq:sqrt-eps-laplacian} we get
\begin{align}\label{eq1-pf-energy}
     \int_0^T\int_D \varphi(x)\xi(t)\left\langle
\mu_{t,x},\vert \cdot \vert^2
\right\rangle
\,dx\,dt
+  \int_0^T\int_D \varphi(x)\xi(t) d\lambda \leq  \dfrac{\mathcal{C}^2}{\alpha} \Vert \varphi\Vert_\infty\Vert \xi\Vert_1.
\end{align}
The first consequence of \eqref{eq1-pf-energy} and  Jensen’s inequality is the  barycenter $$\overline{\mu}:=\langle \mu, A \rangle \in L^\infty(0,T;L^2(D)^d)$$ and satisfies the bound
\begin{align*}
    \Vert \overline{\mu}\Vert_{L^\infty(0,T;L^2(D)^d)}^2 \leq \dfrac{\mathcal{C}^2}{\alpha}.
\end{align*}
On the other hand, by standard diagonal argument we have \begin{align}\label{cv-weak-gradient}
    \nabla u_\varepsilon  \stackrel{*}{\rightharpoonup} \nabla u \text{ in } L^\infty(0, T; L^2(D)^{d\times d}).
\end{align}
By using \eqref{cv-Yg-1} with $\mathbf{g}(z)=z$ (and thus $\mathbf{g}^\infty \equiv 0$), we get 
\begin{align}\label{cv-Yg-1**}
    \nabla u_\varepsilon \,dx\,dt \stackrel{*}{\rightharpoonup}
\left\langle
\mu, A
\right\rangle
\,dx\,dt
 \text{  in }   \mathcal{M}(Q_T)^{d\times d}.
\end{align}
Consequently, by the uniqueness of the limit we deduce $\nabla u=\overline{\mu}:=\langle \mu, A \rangle$.\\
From \eqref{eq1-pf-energy}, we have 
$\displaystyle\int_0^T\int_D \varphi(x)\xi(t) d\lambda \leq  \dfrac{\mathcal{C}^2}{\alpha} \Vert \varphi\Vert_\infty\Vert \xi\Vert_1.$
Therefore, by using disintegration results on finite positive measures and a slicing argument
 $\lambda$ admits the representation $$\lambda=\lambda_t(dx)\otimes dt, \quad [0,T] \to \mathcal{M}^+(\overline{D});\quad t\mapsto \lambda_t \text{ is  is a measurable function.} $$   
\end{proof}
\begin{remark}(Incompressibility and trace constraint) Since $\divg u^\epsilon = 0$ for every $\epsilon > 0$, the gradient sequences satisfy $\tr(\nabla u^\epsilon) = 0$. By the weak continuity of the trace operator, the support of the oscillation measure is strictly constrained to the trace-free subspace of matrices:
    \begin{equation*}
    \supp(\mu_{t,x}) \subset \mathbf{M}_{d \times d,0} := \{ A \in \mathbf{M}_{d \times d} : \tr(A) = 0 \} \quad \text{for a.e. } (t,x) \in Q_T.
    \end{equation*}
\end{remark}
\bigskip

We define the energy of the measure-valued solution for almost every time $t$ as
 \begin{align}\label{energy-definition-MV}
    E(t)= \dfrac{1}{2}\left( \|u(t)\|_{L^2}^2 + \alpha \int_D\left\langle
\mu_{t,x},\vert \cdot \vert^2\right\rangle
\,dx+\alpha \lambda_t(D) \right).
 \end{align}
 Passing to the limit as $\varepsilon \to 0$ in \eqref{eq:energy_identity} gives
 \begin{align}\label{ineq-energy-work}
E(t)+    &  \nu  \int_0^t [\int_D\left\langle
\mu_{s,x},\vert \cdot \vert^2\right\rangle
\,dx+ \lambda_s(D) ] ds    \le \dfrac{1}{2}\left( \|u_0\|_{L^2}^2 + \alpha \|\nabla u_0\|_{L^2}^2 \right) +\int_0^t(f,u)ds
\end{align}
for a.e.  $t\in [0,T].$  Note that $E\in L^\infty([0,T])$, in particular, we have
\begin{align}\label{energy-time-con}
    E(t)+    &  \nu  \int_0^t [\int_D\left\langle
\mu_{s,x},\vert \cdot \vert^2\right\rangle
\,dx+ \lambda_s(D) ] ds    \\& \quad\le \dfrac{1}{2}\left( \|u_0\|_{L^2}^2 + \alpha \|\nabla u_0\|_{L^2}^2 +\int_0^t \|f\|_{2}^2 \, ds\right) \exp\left(  t \right)\leq \dfrac{\mathcal{C}^2}{2}.\notag
\end{align}

\begin{proposition}(Strong  continuity of initial data)\label{prop-con-in-time-sol}
    Let $(u,\mu,\lambda,\mu^\infty)$ be  an admissible measure-valued solution of the second grade fluid equations \eqref{sec-grade-form2-M} in the sense of \autoref{Def-Add-measureVS}. Then
    \begin{align*}
   u \in C(0,T;V_w) \text{ and }     \lim_{t\to 0}   u(t) =u(0)=u_0 \text{ strongly in } V.
\end{align*}
\end{proposition}
\begin{proof}
By using \eqref{strong-cv}, we have $u\in C(0,T;H)$ and \eqref{cv-weak-1} gives $u\in L^\infty(0, T; V)$. By using  that $V\hookrightarrow H,$ \cite[Lem 1.4 p. 263]{Temam2001navier}  ensures $u \in C(0,T;V_w).$  In particular,  $\nabla u \in C(0,T;L_w^2(D)^{d\times d})$ and  by weak lower semi-continuity
\begin{align*}
    \liminf_{t\to 0} \Vert \nabla u(t) \Vert_2^2 \geq \Vert \nabla u(0) \Vert_2^2=\Vert \nabla u_0 \Vert_2^2.
\end{align*}
On the other hand,  by using \eqref{energy-approximation-YM}  we have
\begin{align*}
      \Vert u(t) \Vert_2^2+\alpha  \Vert \nabla u(t) \Vert_2^2&=      \Vert u(t) \Vert_2^2+\alpha\int_D \vert\langle \mu_{x,t},A\rangle\vert^2 dx\\ &\leq  \left( \|u_0\|_{L^2}^2 + \alpha \|\nabla u_0\|_{L^2}^2 +\int_0^t \|f\|_{2}^2 \, ds\right) \exp\left(  t \right).
\end{align*}
Since $u\in  C(0,T;H)$, the last inequality gives $  \displaystyle\limsup_{t\to 0}  \Vert \nabla u(t) \Vert_2^2 \leq  \|\nabla u_0\|_{L^2}^2.$
Therefore, we obtain
\begin{align*}
    \lim_{t\to 0}  \Vert \nabla u(t) \Vert_2^2 =  \|\nabla u_0\|_{L^2}^2.
\end{align*}
Combining the weak convergence with the convergence of the norms yields  the claim.
 \end{proof}

\subsection{Proof of \autoref{THM-exis}}\label{sec-proof-th1}  Let  $\varphi\in
C_c^\infty([0,T)\times D)^d,$ $
\operatorname{div}\varphi=0. 
$ By using   \eqref{time-der-est} and \eqref{non-lin-relation},  $u_\varepsilon$ satisfies 
\begin{align}\label{eq:weak-formulation-epsilon-Passage}
&-\int_0^T
\left[
\int_{D}u_\varepsilon\cdot\partial_t\varphi\,dx
+\alpha\int_{D}
\nabla u_\varepsilon:\nabla\partial_t\varphi\,dx
\right]dt
-\int_{D}
\left(
u_0^\varepsilon\cdot\varphi(0)
+\alpha\nabla u_0^\varepsilon:\nabla\varphi(0)
\right)dx
\\
&\quad
-\int_0^T\int_{D}
(u_\varepsilon\otimes u_\varepsilon):\nabla\varphi\,dx\,dt
-\alpha\sum_{i,j,k=1}^{d}
\int_0^T\int_{D}
u_{k,\varepsilon}\,\partial_j u_{i,\varepsilon}\,
\partial_k\partial_j\varphi_i
\,dx\,dt\notag
\\
&\quad
+\nu\int_0^T\int_{D}
\nabla u_\varepsilon:\nabla\varphi\,dx\,dt
+\alpha\int_0^T\int_{D}
\left[
(\nabla u_\varepsilon)^T\nabla u_\varepsilon
-\nabla u_\varepsilon(\nabla u_\varepsilon)^T
\right]:\nabla\varphi\,dx\,dt\notag\\&=
  \varepsilon  \int_0^T\int_D \mathcal{A}u_\varepsilon\cdot(I-\alpha\Delta)\varphi\,dx\,dt+
\int_0^T( f_\varepsilon,\varphi)\,dt.\notag
\end{align}
Let us  pass to the limit as $\varepsilon\downarrow 0$ in the last equation \eqref{eq:weak-formulation-epsilon-Passage}. 
Since $u_0^\varepsilon$ converges to $u_0$ in $V$,
by using  \autoref{Lem-cv-weak-Step1}, we get  \begin{align*}
     &-\int_0^T
\left[
\int_{D}u_\varepsilon\cdot\partial_t\varphi\,dx
+\alpha\int_{D}
\nabla u_\varepsilon:\nabla\partial_t\varphi\,dx
\right]dt
-\int_{D}
\left(
u_0^\varepsilon\cdot\varphi(0)
+\alpha\nabla u_0^\varepsilon:\nabla\varphi(0)
\right)dx
\\
&\quad
-\int_0^T\int_{D}
(u_\varepsilon\otimes u_\varepsilon):\nabla\varphi\,dx\,dt-\alpha\sum_{i,j,k=1}^{d}
\int_0^T\int_{D}
u_{k,\varepsilon}\,\partial_j u_{i,\varepsilon}\,
\partial_k\partial_j\varphi_i
\,dx\,dt\\
&\quad+\nu\int_0^T\int_{D}
\nabla u_\varepsilon:\nabla\varphi\,dx\,dt\\
&\overset{\text{ as } \varepsilon \downarrow 0 \quad }{\longrightarrow}  -\int_0^T
\left[
\int_{D}u\cdot\partial_t\varphi\,dx
+\alpha\int_{D}
\nabla u:\nabla\partial_t\varphi\,dx
\right]dt
-\int_{D}
\left(
u_0\cdot\varphi(0)
+\alpha\nabla u_0:\nabla\varphi(0)
\right)dx
\\
&\quad
-\int_0^T\int_{D}
(u\otimes u):\nabla\varphi\,dx\,dt-\alpha\sum_{i,j,k=1}^{d}
\int_0^T\int_{D}
u_{k}\,\partial_j u_{i}\,
\partial_k\partial_j\varphi_i
\,dx\,dt\\
&\quad+\nu\int_0^T\int_{D}
\nabla u:\nabla\varphi\,dx\,dt.
 \end{align*}
 On the other hand, notice that $  \displaystyle\lim_{\varepsilon\to 0}\varepsilon  \int_0^T\int_D \mathcal{A}u_\varepsilon\cdot(I-\alpha\Delta)\varphi\,dx\,dt=0.$ Indeed,  we have
 \begin{align*}
     \vert \varepsilon  \int_0^T\int_D \mathcal{A}u_\varepsilon\cdot(I-\alpha\Delta)\varphi\,dx\,dt\vert  &\leq \sqrt{\varepsilon}      \sqrt{\varepsilon}\,
    \norm{\mathcal{A} u_\varepsilon}_{L^2(0,T;L^2(D)^d)}\norm{(I-\alpha\Delta)\varphi}_{L^2(0,T;L^2(D)^d)}
   \\& \leq \frac{\mathcal{C}}{\sqrt{2\alpha}}\sqrt{\varepsilon}     \norm{(I-\alpha\Delta)\varphi}_{L^2(0,T;L^2(D)^d)} \to 0 \text{ as } \varepsilon\downarrow 0.
 \end{align*}
 Since $f_\varepsilon$ converges to $f$ in $L^2(D)^d,$ it follows $\displaystyle\lim_{\varepsilon\to 0}\int_0^T( f_\varepsilon,\varphi)\,dt=\int_0^T( f,\varphi)\,dt$. Finally,  \autoref{Lem-cv-YM},  \autoref{prop-pro-measure} (point (2))  and \autoref{prop-con-in-time-sol} ensure the existence of a measure-valued solution to \eqref{sec-grade-form2-M}   in the sense of  \autoref{Def-MeasureVS}. Since  $(u,\mu,\lambda,\mu^\infty)$ satisfies  the   \textit{measure-valued  energy  inequality} \eqref{energy-time-con},  the  proof of \autoref{THM-exis} is complete.

\section{Weak-strong uniqueness  principle (proof of \autoref{theorem-WSprinciple})}\label{Section-WSUniquness}
First, we present the following remark.
\begin{remark}\label{rmq-en-equ-v}
  Let  $v\in L^\infty(0,T;H^3(D)^d\cap V)$  be the unique strong solution to \eqref{sec-grade-form2-M} then it satisfies the following energy equality 
     \begin{equation}\label{energy_identity-regular}
    \frac{1}{2} \frac{d}{dt} \left( \|v\|_{L^2}^2 + \alpha \|\nabla v\|_{L^2}^2 \right) + \nu  \|\nabla v\|_{L^2}^2  =  ( f,v) \quad \text{ a.e. } t\in [0,T].
\end{equation}
Moreover, let $\chi\in C^\infty_c(]0,T[)$   then
\begin{align*}
    -\int_0^T\int_D\chi^\prime(s) \dfrac{1}{2}(\vert v(s)\vert^2+\alpha\vert \nabla v(s)\vert^2) dxds+\nu\int_0^T\int_D\chi(s)|\nabla v|^2 dx ds=\int_0^T\int_D \chi(s) f(s)v(s)dxds.
\end{align*}
\end{remark}



\subsection{Proof of \autoref{theorem-WSprinciple}}
The relative energy functional evaluating the distance between the weak solution $(u, \mu,\lambda,\mu^\infty)$ and the strong profile $v$  (associated with initial data $v_0$ and force $f$) is designated as:
\begin{equation}\label{eq:rel_def}
\mathcal{E}_{\text{rel}}(t) = \frac{1}{2}\vertvert{u(t)-v(t)}_{L^2}^2 + \frac{\alpha}{2} \int_D \left\langle \mu_{t,x}, |A-\nabla v(t,x)|^2 \right\rangle \,dx + \frac{\alpha}{2}\lambda_t(D).
\end{equation}
Let $\chi\in C_c(]0,T[)$ ( also non-negative function) and recall that $\mathcal{E}_{\text{rel}}\in L^\infty([0,T]).$\\ Notice that ( we use $\displaystyle\iint:=\int_0^T\hspace{-0.35cm}\int_D$ in the following)
\begin{align*}
    \int_0^T\chi^\prime(t)\mathcal{E}_{\text{rel}}(t)dt&=\frac{1}{2}\iint \chi^\prime\vert u\vert^2 dxdt+ +\frac{\alpha}{2} \iint \chi^\prime\left\langle \mu, |A|^2 \right\rangle \,dx dt+\frac{\alpha}{2} \iint \chi^\prime \lambda_t(dx)dt\\
    & +\frac{1}{2}\iint \chi^\prime\vert v\vert^2 dxdt+\frac{\alpha}{2} \iint \chi^\prime|\nabla v|^2  \,dx dt\\
      & -(\iint \chi^\prime u\cdot vdxdt+ \alpha \iint \chi^\prime \nabla u :\nabla v dxdt).
\end{align*}
First, notice that
\begin{align*}
    &-\iint \chi^\prime u\cdot vdxdt- \alpha \iint \chi^\prime \nabla u :\nabla v dxdt\\&=-\iint ( u\cdot  \partial_t(\chi v)+ \alpha   \nabla u : \partial_t (\chi\nabla v) ) dxdt+\iint  (\chi u\cdot  \partial_t v+ \alpha   \chi\nabla u : \partial_t \nabla v  )dxdt\\
    &=-\iint  (u\cdot  \partial_t(\chi v)+ \alpha   \nabla u : \partial_t (\chi\nabla v))  dxdt+\iint (\chi u \cdot \partial_t (v-\alpha\Delta v) ) dxdt.
\end{align*}
By using  \eqref{sec-grade-form2-M},  we get
\begin{align*}
    &\iint \chi u \cdot\partial_t(v-\alpha \Delta v) \,dx\,dt= \iint  \chi (v\otimes v-\alpha v\cdot \nabla[\nabla v])): \nabla  u \,dx\,dt \\
    & -\nu \iint \chi\nabla v :  \nabla u \,dx\,dt -\alpha \iint \chi ((\nabla v)^T\nabla v-\nabla v (\nabla v)^T): \nabla u  \,dx\,dt+\iint  \chi f\cdot  u  \,dx\,dt,
\end{align*}
and  by using   \autoref{Def-MeasureVS} (point 3), we write
\begin{equation*}
\begin{aligned}
&-\iint
[u\cdot\partial_t(\chi v)+\alpha
\left\langle
\mu,A
\right\rangle:\nabla\partial_t(\chi v)]\,dx\,dt
\\
&\quad
=\iint \chi
(u\otimes u):\nabla v\,dx\,dt
+\alpha
\sum_{i,j,k=1}^{d}
\iint \chi
u_k\, \left\langle
\mu,A
\right\rangle_{ij}
\partial_k\partial_j v_i\,dx\,dt
\\
&\quad
-\alpha
\iint \chi
\left\langle
\mu,
A^TA-AA^T
\right\rangle
:\nabla v\,dx\,dt
-\alpha
\iint\chi
\left\langle
\mu^\infty,
\theta^T\theta-\theta\theta^T
\right\rangle
:\nabla v\,\lambda_t(dx)dt
\\
&\quad
-\nu
\iint \chi
\left\langle
\mu,A
\right\rangle:\nabla v\,dx\,dt+
\iint \chi
 f\cdot v \,dx \,dt.
\end{aligned}
\end{equation*}
Therefore, we infer
\begin{align*}
     &-\iint \chi^\prime u\cdot vdxdt- \alpha \iint \chi^\prime \nabla u :\nabla v dxdt\\&\quad =
\iint \chi
(u\otimes u):\nabla v\,dx\,dt
+\alpha
\sum_{i,j,k=1}^{d}
\iint \chi
u_k\, \left\langle
\mu,A
\right\rangle_{ij}
\partial_k\partial_j v_i\,dx\,dt
\\
&\quad
-\alpha
\iint \chi
\left\langle
\mu,
A^TA-AA^T
\right\rangle
:\nabla v\,dx\,dt
-\alpha
\iint\chi
\left\langle
\mu^\infty,
\theta^T\theta-\theta\theta^T
\right\rangle
:\nabla v\,\lambda_t(dx)dt
\\
&\quad
-\nu
\iint \chi
\left\langle
\mu,A
\right\rangle:\nabla v\,dx\,dt+
\iint \chi
 f\cdot v \,dx \,dt\\
 & \quad+ \iint  \chi (v\otimes v-\alpha v\cdot \nabla[\nabla v])): \nabla  u \,dx\,dt -\nu \iint \chi\nabla v :  \nabla u \,dx\,dt \\
    & \quad -\alpha \iint \chi ((\nabla v)^T\nabla v-\nabla v (\nabla v)^T): \nabla u  \,dx\,dt+\iint  \chi f\cdot  u  \,dx\,dt.
\end{align*}
Notice that
\begin{align}
    I_1&=\iint \chi
(u\otimes u):\nabla v\,dx\,dt+\iint  \chi (v\otimes v): \nabla  u \,dx\,dt\notag\\
&=\iint \chi
\big((u-v)\otimes (u-v)\big):\nabla v\,dx\,dt. \label{I1-WS-UNIQ}
\end{align}
Indeed, integrating by parts and using the boundary conditions, $\operatorname{div} u=\operatorname{div}  v=0$ it follows
\begin{align*}
\iint  \chi (v\otimes v): \nabla  u \,dx\,dt&=-\iint  \chi (u\otimes v): \nabla  v \,dx\,dt,\\
   -\iint  \chi (v\otimes u): \nabla  v \,dx\,dt &= -\iint  \chi u\cdot \nabla  (\dfrac{\vert v\vert^2}{2}) \,dx\,dt=\iint  \chi \dfrac{\vert v\vert^2}{2}\operatorname{div} u  \,dx\,dt =0,\\
  -\iint  \chi (v\otimes v): \nabla  v \,dx\,dt &= -\iint  \chi v\cdot \nabla  (\dfrac{\vert v\vert^2}{2}) \,dx\,dt=\iint  \chi \dfrac{\vert v\vert^2}{2}\operatorname{div} v  \,dx\,dt  =0.
\end{align*}
Next, we have
\begin{align*}
    I_2&=\alpha
\sum_{i,j,k=1}^{d}
\iint \chi
u_k\, \left\langle
\mu,A
\right\rangle_{ij}
\partial_k\partial_j v_i\,dx\,dt-\alpha\iint  \chi ( v\cdot \nabla[\nabla v])): \nabla  u \,dx\,dt\\
&=\alpha
\sum_{i,j,k=1}^{d}
\iint \chi
u_k\, \partial_ju_i
\partial_k\partial_j v_i\,dx\,dt-\alpha\iint  \chi ( v\cdot \nabla[\nabla v])): \nabla  u \,dx\,dt.
\end{align*}
Notice that
\begin{align*}
    &\int_D \big( \sum_{i,j,k=1}^{d}
u_k\, \partial_ju_i
\partial_k\partial_j v_i-( v\cdot \nabla[\nabla v])): \nabla  u \big)\,dx\\
&= \sum_{i,j,k=1}^{d}\int_D \big(
u_k\, \partial_ju_i
\partial_k\partial_j v_i-v_k\partial_k\partial_j v_i \partial_j u_i \big)\,dx=\sum_{i,j,k=1}^{d}\int_D 
[u_k-v_k]\big( \partial_ju_i
\partial_k\partial_j v_i\big)\,dx\\
&=\sum_{i,j,k=1}^{d}\int_D 
[u_k-v_k]\big( \partial_ju_i-\partial_jv_i\big)
\partial_k\partial_j v_i\,dx+\sum_{i,j,k=1}^{d}\int_D 
[u_k-v_k]\big( \partial_jv_i\big)
\partial_k\partial_j v_i\,dx\\
&=\sum_{i,j,k=1}^{d}\int_D 
[u_k-v_k]\big( \partial_ju_i-\partial_jv_i\big)
\partial_k\partial_j v_i\,dx+\sum_{i,j,k=1}^{d}\int_D 
[u_k-v_k]
\partial_k \dfrac{\vert\partial_jv_i\vert^2}{2} \,dx.
\end{align*}
By using the boundary conditions and  that $\operatorname{div} u=\operatorname{div} v=0$, we get
\begin{align*}
    \sum_{i,j,k=1}^{d}\int_D 
[u_k-v_k]
\partial_k \dfrac{\vert\partial_jv_i\vert^2}{2} \,dx&=\sum_{k=1}^{d}\int_D 
[u_k-v_k]
\partial_k \dfrac{ \sum_{i,j=1}^{d}\vert\partial_jv_i\vert^2}{2} \,dx\\
&=-\dfrac{1}{2}\int_D \operatorname{div}(u-v) \vert \nabla v\vert^2 dx=0.
\end{align*}
Therefore, we get
\begin{align}
 I_2&=   \alpha\iint  \chi ( u-v)\cdot \nabla[\nabla v]): (\nabla  u -\nabla v) \,dx\,dt \notag\\
 &=\alpha\iint  \chi ( u-v)\cdot \nabla[\nabla v]):  \left\langle
\mu,A-\nabla v
\right\rangle \,dx\,dt. \label{WS-uniq-3}
\end{align}
On the other hand, we have
\begin{align*}
I_3 &= \alpha\iint \chi \left\langle \mu, A^T A - A A^T \right\rangle : \nabla v \, dx  \,dt+ \alpha\iint \chi\Big( (\nabla v)^T \nabla v - \nabla v (\nabla v)^T \Big) : \nabla u \, dx \,dt.
\end{align*}
Set $V = \nabla v$, since $V$ is deterministic with respect to the probability measure $\mu$, we can pull it inside the expectation brackets $\langle \mu, \cdot \rangle$. Using the relation $\nabla u = \langle \mu, A \rangle$,  we write
\begin{align*}
&\left\langle \mu, A^T A - A A^T \right\rangle : \nabla v + \Big( (\nabla v)^T \nabla v - \nabla v (\nabla v)^T \Big) : \nabla u\\&= \left\langle \mu, (A^T A - A A^T) : V + (V^T V - V V^T) : A \right\rangle 
\end{align*}
Recall the following  algebraic identity $(B^T B-B B^T) : B = 0$ for any $B\in \mathbf{M}_{d\times d}$. We then subtract the two zero algebraic identities $(A^TA - A A^T):A = 0$ and $(V^T V - V V^T):V = 0$ from the inner product to get
\begin{align*}
&\left\langle \mu, (A^T A - A A^T) : V + (V^T V - V V^T) : A \right\rangle\\
&= \left\langle  \mu, \Big( (A^T A - A A^T) - (V^T V - V V^T) \Big) : (V - A) \right\rangle . 
\end{align*}
On the other hand, let $E = A - V$, so that $A = V + E$. Expanding the quadratic commutator difference gives:
\begin{align*}
(A^TA-AA^T)-(V^TV-VV^T) &= \left( V^TE+E^TV-VE^T - E V^T \right)+(E^T E -EE^T). 
\end{align*}
Contracting this expanded tensor with $V - A= -E$, the last term $(E^TE-EE^T) :(-E)$ vanishes, leaving only the terms linear in $E$ contracted with $E$, namely
\begin{align*}
\left\langle \mu, (A^T A - A A^T) : V + (V^T V - V V^T) : A \right\rangle &= \left\langle \mu, \left( V E^T + E V^T - V^T E - E^T V \right) : E \right\rangle. 
\end{align*}
Therefore, we get
\begin{align}
   I_3=\alpha\iint \chi \left\langle \mu, \left( \nabla v (A-\nabla v)^T + (A-\nabla v) (\nabla v)^T\right) : A-\nabla v \right\rangle  \,dx\,dt\notag\\
   -\alpha\iint \chi \left\langle \mu, \left(  (\nabla v)^T (A-\nabla v) + (A-\nabla v)^T \nabla v \right) : A-\nabla v \right\rangle  \,dx\,dt.\label{WS-I2-UNIQ}
\end{align}
Concerning the last term $I_4,$ we have
\begin{align}
    I_4&=-\nu
\iint \chi
\left\langle
\mu,A
\right\rangle:\nabla v\,dx\,dt-\nu \iint \chi\nabla v :  \nabla u \,dx\,dt\notag\\
&=-\nu \iint \chi(\nabla u :  \nabla v + \nabla v :  \nabla u)\,dx\,dt \notag\\
&=\nu \iint \chi \vert \nabla u-\nabla v\vert^2\,dx\,dt- \nu \iint \chi \vert \nabla u\vert^2\,dx\,dt-\nu \iint \chi \vert \nabla v\vert^2\,dx\,dt.\label{WS-uniq-4}
\end{align}
By combining the above  identities, we obtain
\begin{align*}
    &\int_0^T\chi^\prime(t)\mathcal{E}_{\text{rel}}(t)dt=\frac{1}{2}\iint \chi^\prime\vert u\vert^2 dxdt+ \frac{\alpha}{2} \iint \chi^\prime\left\langle \mu, |A|^2 \right\rangle \,dx dt+\frac{\alpha}{2} \iint \chi^\prime \lambda_t(dx)dt\\
    & +\frac{1}{2}\iint \chi^\prime\vert v\vert^2 dxdt+\frac{\alpha}{2} \iint \chi^\prime|\nabla v|^2  \,dx dt\\
     & +\iint \chi
\big((u-v)\otimes (u-v)\big):\nabla v\,dx\,dt+\alpha\iint  \chi ( u-v)\cdot \nabla[\nabla v]):  \left\langle
\mu,A-\nabla v
\right\rangle \,dx\,dt
\\
&-\alpha\iint \chi \left\langle \mu, \left(  \nabla v (A-\nabla v)^T + (A-\nabla v) (\nabla v)^T \right): A-\nabla v \right\rangle  \,dx\,dt\\
&+\alpha\iint \chi \left\langle \mu, \left( (\nabla v)^T (A-\nabla v) + (A-\nabla v)^T \nabla v \right) : A-\nabla v \right\rangle  \,dx\,dt\\
&-\alpha
\iint\chi
\left\langle
\mu^\infty,
\theta^T\theta-\theta\theta^T
\right\rangle
:\nabla v\ \lambda_t(dx)dt
\\
&
+\nu \iint \chi \vert \nabla u-\nabla v\vert^2\,dx\,dt- \nu \iint \chi \vert \nabla u\vert^2\,dx\,dt-\nu \iint \chi \vert \nabla v\vert^2\,dx\,dt\\&+
\iint \chi
 f\cdot v \,dx \,dt+\iint  \chi f\cdot  u  \,dx\,dt.
\end{align*}
By using \eqref{energy-definition-MV} and  \autoref{rmq-en-equ-v}, the last identity becomes
\begin{align}
    &\int_0^T\chi^\prime(t)\mathcal{E}_{\text{rel}}(t)dt= \int_0^T\chi^\prime(t)E(t)dt- \nu \iint \chi \vert \nabla u\vert^2\,dx\,dt+\iint  \chi f\cdot  u  \,dx\,dt \label{ineq-SWunique-conc1}\\&+\iint \chi
\big((u-v)\otimes (u-v)\big):\nabla v\,dx\,dt+\alpha\iint  \chi ( u-v)\cdot \nabla[\nabla v]):  \left\langle
\mu,A-\nabla v
\right\rangle \,dx\,dt\notag
\\
&-\alpha\iint \chi \left\langle \mu, \left(  \nabla v (A-\nabla v)^T + (A-\nabla v) (\nabla v)^T \right): A-\nabla v \right\rangle  \,dx\,dt\notag\\
&+\alpha\iint \chi \left\langle \mu, \left( (\nabla v)^T (A-\nabla v) + (A-\nabla v)^T \nabla v \right) : A-\nabla v \right\rangle  \,dx\,dt\notag\\
& -\alpha \iint\chi\left\langle\mu^\infty,\theta^T\theta-\theta\theta^T
\right\rangle:\nabla v\,\lambda_t(dx)dt+\nu \iint \chi \vert \nabla u-\nabla v\vert^2\,dx\,dt.\notag
\end{align}
Now, there exist $C>0$ such that 
\begin{align*}
    \vert \int_D 
\big((u-v)\otimes (u-v)\big):\nabla v\,dx\vert \leq C\Vert \nabla v\Vert_\infty \Vert u-v\Vert_2^2.
\end{align*}
Since $V \hookrightarrow L^4(D)^d,$ there exists $C_D>0$ such that $\Vert u-v\Vert_4\leq C_D \Vert u-v\Vert_V$. Hölder's inequality  ensures
\begin{align*}
      \vert \int_D( u-v)\cdot \nabla[\nabla v]):  \left\langle
\mu,A-\nabla v
\right\rangle \,dx \vert  &\leq C\Vert D^2 v\Vert_4\Vert u-v\Vert_4 \Vert\left\langle
\mu,A-\nabla v
\right\rangle\Vert_2\\
&\leq  CC_D\Vert D^2 v\Vert_4\Vert u-v\Vert_V \Vert\left\langle
\mu,A-\nabla v
\right\rangle\Vert_2\\
& \leq \mathbf{C}\Vert D^2 v\Vert_4\Vert \nabla u-\nabla v\Vert_2 \Vert\left\langle
\mu,A-\nabla v
\right\rangle\Vert_2,
\end{align*}
where $\mathbf{C}=CC_D C_{P}$ and $C_P>0$ is related to Poincaré inequality. Since $\nabla u=\left\langle
\mu,A \right\rangle$,  the last inequality becomes
\begin{align*}
     \vert \int_D( u-v)\cdot \nabla[\nabla v]):  \left\langle
\mu,A-\nabla v
\right\rangle \,dx \vert \leq \mathbf{C}\Vert D^2 v\Vert_4\Vert\left\langle
\mu,A-\nabla v
\right\rangle\Vert_2^2.
\end{align*}
Applying the properties of the Frobenius inner product, we  get
\begin{align*}
    &\vert \int_D \left\langle \mu, \left(  \nabla v (A-\nabla v)^T + (A-\nabla v) (\nabla v)^T \right): A-\nabla v \right\rangle  \,dx\vert\\
&+\vert \int_D  \left\langle \mu, \left( (\nabla v)^T (A-\nabla v) + (A-\nabla v)^T \nabla v \right) : A-\nabla v \right\rangle  \,dx\vert\\
&\leq  4 \Vert \nabla v \Vert_\infty \int_D\left\langle \mu,  \vert A - \nabla v \vert^2 \right\rangle  dx.
\end{align*}
Notice also that
\begin{align*}
    \vert \int_D\left\langle\mu^\infty,\theta^T\theta-\theta\theta^T
\right\rangle:\nabla v\,\lambda_t(dx)\vert \leq 2\Vert \nabla v \Vert_\infty \lambda_t(D).
\end{align*} Thanks to \eqref{ineq-SWunique-conc1}, we write
\begin{align*}
      &-\int_0^T\chi^\prime(t)\mathcal{E}_{\text{rel}}(t)dt\leq  -\int_0^T\chi^\prime(t)E(t)dt+ \nu \iint \chi \vert \nabla u\vert^2\,dx\,dt-\iint  \chi f\cdot  u  \,dx\,dt\\
     & +C\int_0^T\Vert \nabla v\Vert_\infty \chi \Vert u-v\Vert_2^2 dt+\alpha\mathbf{C} \int_0^T\Vert D^2v\Vert_4 \chi \int_D\left\langle
\mu,\vert A-\nabla v\vert^2
\right\rangle dx dt\\
&+4\alpha \int_0^T\Vert \nabla v \Vert_\infty    \chi \big( \int_D\left\langle \mu,  \vert A - \nabla v \vert^2 \right\rangle  dx+\lambda_t(D)) ds-\nu\iint \chi \vert \nabla u-\nabla v\vert^2\,dx\,dt.
\end{align*}
By using the  Sobolev embedding $H^3(D) \hookrightarrow W^{1,\infty}(D) \cap W^{2,4}(D) $, we arrive 
\begin{align}\label{energy-ineq-step1}
        &-\int_0^T\chi^\prime(t)\mathcal{E}_{\text{rel}}(t)dt+\nu \iint \chi \vert \nabla u-\nabla v\vert^2\,dx\,dt\\&\leq  -\int_0^T\chi^\prime(t)E(t)dt+ \nu \iint \chi \vert \nabla u\vert^2\,dx\,dt-\iint  \chi f\cdot  u  \,dx\,dt+\mathbf{M}\int_0^T \Vert v\Vert_{H^3(D)^d}  \chi \mathcal{E}_{\text{rel}}(t)dt, \notag
\end{align}
where $\mathbf{M}>0$ independent of $v$ and $(u,\mu,\mu^\infty,\lambda)$.\\

Finally, let $0< s<r< T$ and $(\chi_n)_n$ be   a piecewise-linear, Lipschitz continuous function that equals $1$ on $[s,r]$ and $0$ on $[0,s-1/n]\cup [r+1/n,T]$ such that 
\begin{align*}
    \chi_n^\prime(z)=n1_{[s-1/n,s]}(z)-n1_{[r,r+1/n]}(z).
\end{align*}
Set $\chi=\chi_n$ in \eqref{energy-ineq-step1} and let $n\uparrow +\infty,$ Lebesgue differentiation theorem together with the fact $E, \mathcal{E}_{rel}\in L^\infty([0,T])$ yield
\begin{align*}
        &\mathcal{E}_{\text{rel}}(r)-\mathcal{E}_{\text{rel}}(s)+ \nu \int_s^r\int_D \vert \nabla u-\nabla v\vert^2\,dx\,dt\\&\leq  E(r)-E(s)+ \nu \int_s^r\int_D \vert \nabla u\vert^2\,dx\,dt-\int_s^r\int_D   f\cdot  u  \,dx\,dt+\mathbf{M}\int_s^r \Vert v\Vert_{H^3(D)^d}   \mathcal{E}_{\text{rel}}(t)dt. \notag
\end{align*}
Recall that
\begin{align*}
\mathcal{E}_{\text{rel}}(s)&=E(s) +\frac{1}{2}\int_D \vert v(s)\vert^2 dx+\frac{\alpha}{2} \int_D |\nabla v(s)|^2  \,dx \\
      &\quad -(\int_D u(s)\cdot v(s)dx+ \alpha \int_D \nabla u(s) :\nabla v(s) dx).
\end{align*}
Therefore, we get
\begin{align*}
        \mathcal{E}_{\text{rel}}(r)&\leq  
   E(r)     +\frac{1}{2}\int_D \vert v(s)\vert^2 dx+\frac{\alpha}{2} \int_D |\nabla v(s)|^2  \,dx \\
      & \quad-(\int_D u(s)\cdot v(s)dx+ \alpha \int_D \nabla u(s) :\nabla v(s) dx)\\ 
        &\quad+ \nu \int_s^r\int_D \vert \nabla u\vert^2\,dx\,dt-\int_s^r\int_D   f\cdot  u  \,dx\,dt+\mathbf{M}\int_s^r \Vert v\Vert_{H^3(D)^d}   \mathcal{E}_{\text{rel}}(t)dt. 
\end{align*}
Since $u \in C(0,T;V_w)$, by \autoref{prop-con-in-time-sol} we can pass to the limit as $s\to 0$ and get
\begin{align*}
        \mathcal{E}_{\text{rel}}(r)&\leq  
   E(r)     -\frac{1}{2}\int_D \vert v_0\vert^2 dx-\frac{\alpha}{2} \int_D |\nabla v_0|^2  \,dx + \nu \int_0^r\int_D \vert \nabla u\vert^2\,dx\,dt-\int_0^r\int_D   f\cdot  u  \,dx\,dt\notag\\&\quad+\mathbf{M}\int_0^r \Vert v\Vert_{H^3(D)^d}   \mathcal{E}_{\text{rel}}(t)dt. 
\end{align*}
By using  the admissibility criteria \eqref{ineq-energy-work}, we get
\begin{align}\tag{Relative-energy}\label{relative-energy-inequality-MVS}
      &\mathcal{E}_{\text{rel}}(r)\leq  \mathbf{M}\int_0^r \Vert v\Vert_{H^3(D)^d}   \mathcal{E}_{\text{rel}}(t)dt,
\end{align}
which gives  $\mathcal{E}_{\text{rel}}(r)=0$ for a.e. $r\in [0,T]$ as far as $v\in L^\infty(0,T;V\cap H^3(D)^d )$ and the proof is complete. $\hspace{14cm}\square$

\section{Convergence of \eqref{sec-grade-form2-M} to \eqref{eq:NS} as $\alpha\downarrow 0$ (proof of \autoref{THM-cv-to-NS})}\label{Sec:cv-NS}
In this section, we assume $f\in L^2(D)^d.$
Let $\nu>0$, we want to pass to the limit as $\alpha \to 0$ in \eqref{eq:MV-weak}.
First, we have the following result.
\begin{lemma}[approximation of initial data]\label{lemma-approximation-initial}
    Let $\mathbf{u}_0\in H$ and $\alpha>0$, there exists a unique  $u_0^\alpha \in V \cap H^2(D)^d$ satisfies
\begin{align}\label{control-regu-alpha}
\dfrac{1}{2}   \Vert u_0^\alpha \Vert_2^2 +\alpha \Vert \nabla  u_0^\alpha\Vert_2^2\leq  \dfrac{1}{2}     \Vert \mathbf{u}_0 \Vert_2^2.
\end{align}
 and 
 $u_0^\alpha$ converges strongly to $\mathbf{u}_0$  in $L^2(D)^d,$ as $\alpha \to 0.$
\end{lemma}
\begin{proof}
   Let $\alpha>0$ and   $\mathbf{u}_0\in H$. Denote by $u_0^\alpha \in V \cap H^2(D)^d$ (\autoref{Prop-regu-Stokes})  the unique solution  of Stokes problem \eqref{Stokes1} with $g=\mathbf{u}_0.$ Using  $u_0^\alpha$ as test function in \eqref{Stokes1}, we get
\begin{align*}
    \Vert u_0^\alpha \Vert_2^2 +\alpha \Vert \nabla  u_0^\alpha\Vert_2^2=\int_D u_0^\alpha u_0dx \leq \dfrac{1}{2}     \Vert \mathbf{u}_0 \Vert_2^2+ \dfrac{1}{2}   \Vert u_0^\alpha \Vert_2^2,
\end{align*}
which gives  \eqref{control-regu-alpha}. Next, a standard argument (see \textit{e.g.} \cite[Lem. 14]{Yassine-JFA}) ensures that  $u_0^\alpha$ converges strongly to $\mathbf{u}_0$  in $L^2(D)^d,$ as $\alpha \to 0.$ 
\end{proof}

\subsection{Uniform estimates with respect to $\alpha$}
Let $\alpha>0,$ thanks to \autoref{THM-exis} there exists $(u_\alpha, \mu_\alpha,\lambda_\alpha,\mu^\infty_\alpha)$ such that
\begin{itemize}
    \item   $u_\alpha\in
L^\infty\bigl(0,T;V\bigr)
\cap
C\bigl(0,T;V_w\bigr) \cap C([0,T];H)$, $\partial_t u_\alpha  \in  L^2(0, T; \mathbf{H}^{-1}(D))$ and \begin{align*} 
&\mu_\alpha \in
L^\infty_w\bigl(Q_T;\mathcal{P}(\mathbb{R}^{d\times d})\bigr),\quad 
\lambda_\alpha \in \mathcal{M}^+(\overline{Q_T}), \quad
\mu^\infty_\alpha \in
L^\infty_w\bigl(
\overline{Q_T},\lambda;
\mathcal{P}(\mathbb{S}^{d^2-1})
\bigr).
\end{align*}
\item For every
$
\varphi\in
C_c^\infty([0,T)\times D)^d,
\quad
\operatorname{div}\varphi=0,
$ it holds
\begin{equation}
\label{eq:MV-weak-Section-alpha-limit}
\begin{aligned}
&-\int_0^T\int_{D}
[u_\alpha\cdot\partial_t\varphi+\alpha
\left\langle
\mu_\alpha,A
\right\rangle:\nabla\partial_t\varphi]\,dx\,dt
-\int_{D}[
u_0^\alpha\cdot\varphi(0)\,+\alpha
\nabla u_0^\alpha:\nabla\varphi(0)]\,dx
\\
&\quad
-\int_0^T\int_{D}
(u_\alpha\otimes u_\alpha):\nabla\varphi\,dx\,dt
-\alpha
\sum_{i,j,k=1}^{d}
\int_0^T\int_{D}
u_{k,\alpha}\, \left\langle
\mu_\alpha,A
\right\rangle_{ij}
\partial_k\partial_j\varphi_i\,dx\,dt
\\
&\quad
+\alpha
\int_{Q_T}
\left\langle
\mu_\alpha,
A^TA-AA^T
\right\rangle
:\nabla\varphi\,dx\,dt
+\alpha
\int_{Q_T}
\left\langle
\mu^\infty_\alpha,
\theta^T\theta-\theta\theta^T
\right\rangle
:\nabla\varphi\,d\lambda_\alpha
\\
&\quad
+\nu
\int_0^T\int_{D}
\left\langle
\mu_\alpha,A
\right\rangle:\nabla\varphi\,dx\,dt=
\int_0^T
( f,\varphi)dt.
\end{aligned}
\end{equation}
\item $\lambda_\alpha=\lambda_{\alpha,t}(dx)\otimes dt$ and the following energy inequality holds
\begin{align}\label{energy-inequlity-Section-alpha-limit}
    &\dfrac{1}{2}\left( \|u_\alpha(t)\|_{L^2}^2 + \alpha \int_D\left\langle
\mu_{\alpha,t,x},\vert \cdot \vert^2\right\rangle
\,dx+\alpha \lambda_{\alpha,t}(D) \right)\\&+      \nu  \int_0^t [\int_D\left\langle
\mu_{\alpha,s,x},\vert \cdot \vert^2\right\rangle
\,dx+ \lambda_{\alpha,s}(D) ] ds  \notag \\&\le \dfrac{1}{2}\left( \|u_0^\alpha\|_{L^2}^2 + \alpha \|\nabla u_0^\alpha\|_{L^2}^2\right) +\int_0^t \int_D f\cdot u_\alpha \,dx\,dt, \notag\end{align}
\item We have $\nabla u_\alpha(t,x)
=
\left\langle
\mu_{\alpha,t,x},A
\right\rangle= 
\displaystyle\int_{\mathbb{R}^{d^2}} A\,d\mu_{\alpha,t,x}(A) $
for a.e.  $(t,x)\in Q_T .$ 
\end{itemize}
We have the following result.
\begin{lemma}\label{lem-bd-NS-passage} There exists $\mathbf{M}>0$ independent of $\alpha$ and $\nu$ such that 
\begin{align*}
  &  \text{ For any } t\in  [0,T]: \quad        \dfrac{1}{2}\|u_\alpha(t)\|_{2}^2+      \nu     \int_0^t\Vert \nabla u_\alpha\Vert_2^2ds \leq \mathbf{M},\\
        &\dfrac{1}{2}\left(  \alpha \int_D\left\langle
\mu_{\alpha,t,x},\vert \cdot \vert^2\right\rangle
\,dx+\alpha \lambda_{\alpha,t}(D) \right)+      \nu  \int_0^t [\int_D\left\langle
\mu_{\alpha,s,x},\vert \cdot \vert^2\right\rangle
\,dx+ \lambda_{\alpha,s}(D) ] ds  \le \mathbf{M},
\end{align*}
for a.e. $t\in [0,T].$
\end{lemma}
\begin{proof}
Let $t\in [0,T].$ Since $\nabla u_\alpha(t,x)=\left\langle
\mu_{\alpha,t,x},A
\right\rangle$ with $\mu_\alpha \in
L^\infty_w\bigl(Q_T;\mathcal{P}(\mathbb{R}^{d\times d})\bigr)$,   Jensen’s inequality gives
\begin{align*}
    \int_0^t\Vert \nabla u_\alpha\Vert_2^2ds \leq  \int_0^t \int_D\left\langle
\mu_{\alpha,s,x},\vert \cdot \vert^2\right\rangle
\,dx  ds.
\end{align*}
Hence, \eqref{energy-inequlity-Section-alpha-limit} together with  \eqref{control-regu-alpha} ensure
    \begin{align}\label{ineq-S-9-Gronwall}  \dfrac{1}{2}\|u_\alpha(t)\|_{2}^2+      \nu     \int_0^t\Vert \nabla u_\alpha\Vert_2^2ds&\leq \dfrac{1}{2}     \Vert \mathbf{u}_0 \Vert_2^2+\int_0^t \int_D f\cdot u_\alpha \,dx\,dt \\
    &\leq \dfrac{1}{2}     \Vert \mathbf{u}_0 \Vert_2^2+\dfrac{1}{2} \int_0^T \Vert f(s)\Vert_2^2ds+\dfrac{1}{2} \int_0^t\|u_\alpha(s)\|_{2}^2 ds.\notag\end{align}
     Grönwall's inequality ensures
    \begin{align}\label{ineq-1-control-time}
        \dfrac{1}{2}\|u_\alpha(t)\|_{2}^2+      \nu     \int_0^t\Vert \nabla u_\alpha\Vert_2^2ds \leq (\dfrac{1}{2}     \Vert \mathbf{u}_0 \Vert_2^2+\dfrac{1}{2} \displaystyle\int_0^T \Vert f(s)\Vert_2^2ds)e^t \leq \mathbf{M}.
    \end{align}
By using the last inequality and \eqref{energy-inequlity-Section-alpha-limit}, we also deduce
\begin{align}\label{estimate-measurs}
    &\dfrac{1}{2}\left(  \alpha \int_D\left\langle
\mu_{\alpha,t,x},\vert \cdot \vert^2\right\rangle
\,dx+\alpha \lambda_{\alpha,t}(D) \right)+      \nu  \int_0^t [\int_D\left\langle
\mu_{\alpha,s,x},\vert \cdot \vert^2\right\rangle
\,dx+ \lambda_{\alpha,s}(D) ] ds  \le \mathbf{M}. \end{align}
\end{proof}
\begin{lemma}\label{Lem-time-der-NS}
       $(\partial_tu_\alpha)_\alpha$  is uniformly  bounded with respect to $\alpha$ in  $L^1(0,T;\mathbb{Y}^*)$, where $\mathbb{Y}=D((\mathbb{P}\Delta)^2).$
\end{lemma}
\begin{proof}
Without loss of generality,  assume that $\alpha \in ]0,1].$
Let $\chi\in
C_c^\infty(]0,T[)$ and $\phi \in
C_c^\infty(D)$  such that $
\operatorname{div}\phi=0,
$  we have
\begin{align*}
    -\int_0^T \partial_t\chi\int_{D}
[u_\alpha\cdot \phi+\alpha
\left\langle
\mu_\alpha,A
\right\rangle:\nabla\phi]\,dx \,dt&=-\int_0^T  \partial_t\chi\int_{D}
[u_\alpha\cdot\phi+\alpha
\nabla u_\alpha:\nabla\phi]\,dx\,dt\\
&=-\int_0^T \partial_t\chi\int_{D}
u_\alpha\cdot(\phi-\alpha \Delta\phi)\,dx\,dt.
\end{align*}
Since $\partial_tu_\alpha\in   L^2(0, T; \mathbf{H}^{-1}(D))$ and by using the last identity, we can write
\begin{align}\label{time-der-ident-S9}
        -\int_0^T \partial_t\chi\int_{D}
     [u_\alpha\cdot \phi+\alpha
     \left\langle
     \mu_\alpha,A
     \right\rangle:\nabla\phi]\,dx \,dt= \int_0^T \chi\langle
\partial_tu_\alpha,\phi-\alpha \Delta\phi\rangle_{H^{-1},H^1_0}  dt.\end{align}
Now, recall that $\mathcal{A}=-\mathbb{P}\Delta$ the Stokes operator and set $D(\mathcal{A}^2)=\mathbb{Y}$ endowed with the norm $\Vert f\Vert_{\mathbb{Y}}=\Vert  \mathbf{S^2} f\Vert_2$. As usual, we denote by $\mathbb{Y}^*$ the dual space of $\mathbb{Y}.$\\

Let $\phi\in \mathbb{Y}$ and denote by $\phi_\alpha$ the solution of  the generalized Stokes problem \eqref{Stokes1} with $g=\phi$, then $\phi_\alpha\in  D(\mathcal{A}^3) \subset H^6(D)^d \cap V$ (see \textit{e.g.} \cite[Prop. 4.12]{Constantin1988navier}) and satisfies
\begin{align*}
\Vert \phi_\alpha\Vert_{H^4} \leq C \Vert \mathcal{A}^2\phi_\alpha \Vert_{2} \text{ since } D(\mathcal{A}^2) \subset H^4(D)^d.
\end{align*}
By using the eigenfunctions of $\mathcal{A}$ as an orthonormal base  of $L^2(D)^d$, we get the following (see  \textit{e.g.} \cite[Section 5]{Busuioc2018})
\begin{align}
	\Vert \phi_\alpha\Vert_{H^4} \leq \mathbf{C} \Vert \mathcal{A}^2\phi_\alpha \Vert_{2} \leq  \mathbf{C} \Vert \mathcal{A}^2\phi \Vert_{2} =\mathbf{C}\Vert \phi \Vert_{\mathbb{Y}}.
\end{align}

Set $\varphi=\phi_\alpha\chi$ in  \eqref{eq:MV-weak}  and  by using \eqref{time-der-ident-S9}, we get (in the sense of distributions)
\begin{equation*}
\begin{aligned}
&\langle
\partial_tu_\alpha,\phi_\alpha-\alpha \Delta\phi_\alpha\rangle_{H^{-1},H^1_0}=\int_{D}
(u_\alpha\otimes u_\alpha):\nabla\phi_\alpha\,dx
+\alpha
\sum_{i,j,k=1}^{d}
\int_{D}
u_{k,\alpha}\, \left\langle
\mu_\alpha,A
\right\rangle_{ij}
\partial_k\partial_j\phi_{i,\alpha}\,dx
\\
&\quad
-\alpha
\int_{D}
\left\langle
\mu_\alpha,
A^TA-AA^T
\right\rangle
:\nabla\phi_\alpha\,dx
-\alpha
\int_{D}
\left\langle
\mu^\infty_\alpha,
\theta^T\theta-\theta\theta^T
\right\rangle
:\nabla\phi_\alpha\,\lambda_{\alpha,t}(dx)
\\
&\quad
-\nu
\int_{D}
\left\langle
\mu_\alpha,A
\right\rangle:\nabla\phi_\alpha\,dx+
\int_Df\cdot\phi_\alpha \, dx.
\end{aligned}
\end{equation*}
On one hand,  since $\operatorname{div} u_\alpha=0$ we have 
\begin{align}\label{time-deri-link}
\langle\partial_tu_\alpha,\phi\rangle_{\mathbb{Y}^*,\mathbb{Y}}=\langle\partial_tu_\alpha,\phi_\alpha-\alpha \Delta\phi_\alpha\rangle_{H^{-1},H^1_0}. 
\end{align}
 On the other hand, notice that
\begin{align*}
  \vert   \int_{D}
(u_\alpha\otimes u_\alpha):\nabla\phi_\alpha\,dx\vert \leq \Vert u_\alpha \Vert_2^2\Vert \nabla\phi_\alpha \Vert_\infty \leq C\Vert u_\alpha \Vert_2^2  \Vert \phi_\alpha \Vert_{H^4} \leq \mathbf{C}C\Vert u_\alpha \Vert_2^2  \Vert \phi \Vert_{\mathbb{Y}} , 
\end{align*}
where $C>0$ and  depends only on $H^4(D) \hookrightarrow W^{1,\infty}(D)$.  Similarly,
there exists $C>0$, related to  $H^4(D) \hookrightarrow W^{2,4}(D)$, independent of $\alpha$ such that
\begin{align}\label{unifrom-alpha-1}
   \vert \sum_{i,j,k=1}^{d}
\int_{D}
u_{k,\alpha}\, \left\langle
\mu_\alpha,A
\right\rangle_{ij}
\partial_k\partial_j\phi_{i,\alpha}\,dx\vert &\leq  C\Vert u_\alpha \Vert_4\Vert \nabla u_\alpha \Vert_2 \Vert D^2\phi_\alpha\Vert_4 \\&\leq C \Vert u_\alpha\Vert_V^2\Vert  \phi_\alpha\Vert_{H^4}\leq C\mathbf{C}\Vert u_\alpha \Vert_V^2  \Vert \phi \Vert_{\mathbb{Y}},\notag
\end{align}
where we used Hölder's inequality to get the first inequality.
Next, notice that 
\begin{align*}
    \nu
\vert \int_{D}
\left\langle
\mu_\alpha,A
\right\rangle:\nabla\phi_\alpha\,dx\vert &\leq \nu \Vert \nabla u_\alpha \Vert_2\Vert \nabla \phi_\alpha\Vert_2 \leq  \nu \mathbf{C}\Vert \nabla u_\alpha \Vert_2\Vert  \phi\Vert_{\mathbb{Y}},\\
\vert 
\int_Df\cdot\phi_\alpha \, dx\vert &\leq \Vert f \Vert_2\Vert \phi_\alpha \Vert_2 \leq  \Vert f \Vert_2 \Vert  \phi\Vert_{\mathbb{Y}}.
\end{align*}
By using that $\mu_\alpha \in L^\infty_w\bigl(Q_T;\mathcal{P}(\mathbb{R}^{d\times d})\bigr)$,
there exists $C>0$ independent of $\alpha$ such that
\begin{align}\label{unifrom-alpha-2}
\vert\int_{D}
\left\langle
\mu_\alpha,
A^TA-AA^T
\right\rangle
:\nabla\phi_\alpha\,dx\vert &\leq  C \Vert  \nabla\phi_\alpha\Vert_\infty  \int_D \left\langle
\mu_\alpha,
\vert A\vert^2\right\rangle dx\\
&\leq  C \Vert  \phi_\alpha\Vert_{H^4}  \int_D \left\langle
\mu_\alpha,
\vert A\vert^2\right\rangle dx \leq  C \Vert  \phi\Vert_{\mathbb{Y}}  \int_D \left\langle
\mu_\alpha,
\vert A\vert^2\right\rangle dx.\notag
\end{align}
Similar argument to the last one ensures
\begin{align}\label{unifrom-alpha-3}
 \vert
\int_{D}
\left\langle
\mu^\infty_\alpha,
\theta^T\theta-\theta\theta^T
\right\rangle
:\nabla\phi_\alpha\,\lambda_{\alpha,t}(dx)\vert &\leq C  \Vert  \nabla\phi_\alpha\Vert_\infty \lambda_{\alpha,t}(D)\\
&\leq C \Vert  \phi_\alpha\Vert_{H^4} \lambda_{\alpha,t}(D) \leq  C \Vert  \phi\Vert_{\mathbb{Y}} \lambda_{\alpha,t}(D).\notag
\end{align}
By using   \eqref{time-deri-link} and the above estimates, there exists $\mathbf{B}>0$ independent of $\alpha$ such that
\begin{align}
    \vert \langle\partial_tu_\alpha,\phi\rangle_{\mathbb{Y}^*,\mathbb{Y}}\vert  \leq \mathbf{B}\big( \Vert u_\alpha \Vert_2^2+\Vert \nabla u_\alpha \Vert_2^2+ \Vert f \Vert_2+  \int_D \left\langle
\mu_\alpha,
\vert A\vert^2\right\rangle dx+\lambda_{\alpha,t}(D)\big) \Vert  \phi\Vert_{\mathbb{Y}} 
\end{align}
Therefore,  by using \eqref{ineq-1-control-time} and  \eqref{estimate-measurs}, we deduce that 
\begin{align*}
   (\partial_tu_\alpha)_\alpha  \text{ is bounded in } L^1(0,T;\mathbb{Y}^*).
\end{align*}
\end{proof}
\subsection{Convergence to the incompressible Navier-Stokes equations}
\begin{lemma}\label{Lem-cv-weak-Step1}
    There exists a subsequence of $(u_\alpha)_\alpha$ (denoted by the same way)  and $u\in  L^\infty(0, T; H)$ such that:
\begin{alignat}{2}
 \label{cv-weak-1-S8}   u_\alpha &\xrightharpoonup{\quad} u &&\quad \text{weakly-* in } L^\infty(0, T; H) \text{ and }  u_\alpha \xrightharpoonup{\quad}   u \quad \text{weakly in } L^2(0, T; V),\\
  \label{time-deri-cv-S8}   \partial_t u_\alpha &\xrightharpoonup{\quad} \partial_t u &&\quad \text{weakly in } L^2(0, T; \mathbb{Y}^*).
\end{alignat}
For any  $t\in [0,T],$ we have    
   $ u_\alpha(t) \xrightharpoonup{\quad} u(t) \text{ weakly in }  H$
and 
\begin{align}\label{strong-cv-S8}
  u_\alpha  \text{ converges strongly to } u  \text{ in } L^2(0,T;H).  
\end{align}
Moreover, $u$ is a weak solution of finite energy  to Navier-Stokes equations in the sense of \autoref{Def-weak-sol-NS}.
\end{lemma}
\begin{proof}
 First, \eqref{cv-weak-1-S8} and \eqref{time-deri-cv-S8} are consequence of    \autoref{lem-bd-NS-passage},  \autoref{Lem-time-der-NS} and the Banach–Alaoglu theorem. Next, let  $t\in [0,T]$ we have  
    \begin{align}\label{Lem-wc-time-S8}
    u_\alpha(t) \xrightharpoonup{\quad} u(t) \quad \text{weakly in }  H.        
    \end{align}
Indeed,   \eqref{ineq-1-control-time} ensures the boundedness of $(u_\alpha(t))_\alpha$ in $H$ for any $t\in [0,T],$ which ensures the convergence to some limit $\xi_t$ in first step by Banach–Alaoglu theorem. 
    Additionally, \eqref{cv-weak-1-S8} and \eqref{time-deri-cv-S8} ensure the  weak convergence of $u_\varepsilon(t)$ to $u(t)$ in $\mathbb{Y}^{*}$. Since $H\hookrightarrow \mathbb{Y}^*$, the claim follows.
  On the other hand,    \autoref{lem-bd-NS-passage} and   \autoref{Lem-time-der-NS} ensure that $(u_\alpha)_\alpha$ is bounded in the Banach space $\widetilde{\mathbb{X}}$ where 
\begin{align*}
\widetilde{\mathbb{X}}=\{h:  h\in L^2(0,T;V) \cap L^\infty(0,T;H); \quad\partial_t h\in  L^1(0, T;\mathbb{Y}^{*})\}.
\end{align*}
Since $ V \hookrightarrow_c H  \hookrightarrow \mathbb{Y}^* $ where $\hookrightarrow_c$ denotes the compact embedding,  Aubin-Lions-Simon theorem  \cite[Corollary 4]{Simoncompact} ensures  that $(u_\alpha)_\alpha$ is relatively compact in $L^2(0,T;H)$. Consequently, we get 
\begin{align}\label{strong-cv-pf-S8}
  u_\alpha  \text{ converges strongly to } u  \text{ in } L^2(0,T;H).  
\end{align}

Let $
\varphi\in
C_c^\infty([0,T)\times D)^d$ such that $
\operatorname{div}\varphi=0,
$ then
\begin{align*}
  I_\alpha= & -\alpha
\sum_{i,j,k=1}^{d}
\int_0^T\int_{D}
u_{k,\alpha}\, \left\langle
\mu_\alpha,A
\right\rangle_{ij}
\partial_k\partial_j\varphi_i\,dx\,dt
+\alpha
\int_{Q_T}
\left\langle
\mu_\alpha,
A^TA-AA^T
\right\rangle
:\nabla\varphi\,dx\,dt
\\&+\alpha
\int_{Q_T}
\left\langle
\mu^\infty_\alpha,
\theta^T\theta-\theta\theta^T
\right\rangle
:\nabla\varphi\,d\lambda_\alpha \to 0 \text{ as } \alpha \to 0. 
\end{align*}
Indeed, along the lines of \eqref{unifrom-alpha-1}-\eqref{unifrom-alpha-3} we get the existence of $\mathcal{Z}>0$ (independent of $\alpha$) such that 
\begin{align*}
    \vert I_\alpha\vert \leq \alpha  \mathcal{Z}\Vert \phi \Vert_{\mathbb{Y}} \big(  \int_0^T\Vert u_\alpha \Vert_V^2 ds  +  \int_0^T  \int_D \left\langle
\mu_\alpha,
\vert A\vert^2\right\rangle dx dt+ \int_0^T \lambda_{\alpha,t}(D)\big) dt \to 0,
\end{align*}
since  there exists $\mathbf{M}>0$ independent of $\alpha$ (see \autoref{lem-bd-NS-passage}) such that
\begin{align*}      
\nu  \int_0^T [\int_D\left\langle
\mu_{\alpha,s,x},\vert \cdot \vert^2\right\rangle
\,dx+ \lambda_{\alpha,s}(D) ] ds  \le \mathbf{M}.
\end{align*}
Also, notice that
\begin{align*}
    \vert \int_0^T\int_{D}\alpha
\left\langle
\mu_\alpha,A
\right\rangle:\nabla\partial_t\varphi]\,dx\,dt \vert \leq \alpha (\int_0^T\Vert u_\alpha\Vert_V^2 dt)^{1/2}  (\int_0^T\Vert \nabla\partial_t\varphi\Vert_2^2 dt)^{1/2} \to 0 \text{ as } \alpha\to 0. 
\end{align*}
Cauchy–Schwarz inequality gives 
\begin{align}\label{Cauchy-initial-zer0}
    \vert \int_{D}[\alpha
\nabla u_0^\alpha:\nabla\varphi(0)]\,dx\vert \leq \alpha \Vert \nabla u_0^\alpha\Vert_2 \Vert  \nabla\varphi(0)\Vert_2 \leq   \sqrt{\alpha}     \Vert \mathbf{u}_0 \Vert_2  \Vert\nabla\varphi(0)\Vert_2 \to 0 \text{ as } \alpha \to 0,
\end{align}
where we used \eqref{control-regu-alpha}.
Recall that $\left\langle
\mu_\alpha,A
\right\rangle=\nabla u_\alpha$.
By using \eqref{cv-weak-1-S8} and  \eqref{strong-cv-S8}, we can pass to the limit in \eqref{eq:MV-weak-Section-alpha-limit} and get 
\begin{equation}
\label{eq:MV-weak-Section-alpha-limit-NS}
\begin{aligned}
&-\int_0^T\int_{D}
u\cdot\partial_t\varphi\,dx\,dt
-\int_{D}
\mathbf{u}_0\cdot\varphi(0)\,\,dx
-\int_0^T\int_{D}
(u\otimes u):\nabla\varphi\,dx\,dt
\\
&\quad
+\nu
\int_0^T\int_{D} \nabla u:\nabla\varphi\,dx\,dt=
\int_0^T
( f,\varphi)dt.
\end{aligned}
\end{equation}
Since $u\in L^\infty(0,T;H)\cap L^2(0,T;V), \mathbf{u}_0\in H$ and $f\in L^2(D)^d$, one deduces also that
$u\in C(0,T;H_w)$ and
\begin{align*}
&\langle
\partial_t u,\varphi\rangle_{V^*,V}
-\int_{D}
(u\otimes u):\nabla\varphi\,dx
+\nu
\int_{D} \nabla u:\nabla\varphi\,dx=
\int_D f\cdot\varphi \,dx \text{ for all } \varphi\in V.
\end{align*}

Consequently, the initial condition is understood in the following sense:
\begin{align*}
     \lim_{t\to 0}   u(t) =u(0)=u_0 \text{ weakly in } H.
\end{align*}
Finally, recall that $(u_\alpha)_\alpha$ satisfies (see \eqref{ineq-S-9-Gronwall}) the following inequality
\begin{align*}  \dfrac{1}{2}\|u_\alpha(t)\|_{2}^2+      \nu     \int_0^t\Vert \nabla u_\alpha\Vert_2^2ds&\leq \dfrac{1}{2}     \Vert \mathbf{u}_0 \Vert_2^2+\int_0^t \int_D f\cdot u_\alpha \,dx\,ds. 
\end{align*}
By using  \eqref{cv-weak-1-S8} and \eqref{Lem-wc-time-S8}, we decuce that $u$ satisfies 
\begin{align*}  
\text{ For any } t\in [0,T]: \quad \dfrac{1}{2}\|u(t)\|_{2}^2+      \nu     \int_0^t\Vert \nabla u\Vert_2^2ds&\leq \dfrac{1}{2}     \Vert \mathbf{u}_0 \Vert_2^2+\int_0^t \int_D f\cdot u \,dx\,ds. 
\end{align*}
\end{proof}

\section{Convergence of \eqref{sec-grade-form2-M} to  \eqref{eq:Euler} as $\nu,\alpha\downarrow 0$ (proof of \autoref{THm-cv-to-Euler})}\label{sec-cv-Euler}


Let $\alpha>0$ and $\nu>0$. 
Thanks to \autoref{THM-exis}, there exists $(u_{\alpha,\nu}, \mu_{\alpha,\nu},\lambda_{\alpha,\nu},\mu^\infty_{\alpha,\nu})$  satisfying \eqref{eq:MV-weak-Section-alpha-limit} and  \eqref{energy-inequlity-Section-alpha-limit}. On the other hand, 
from  \eqref{ineq-S-9-Gronwall} we have
\begin{align}\label{estimate-Euler-1}  \dfrac{1}{2}\|u_{\alpha,\nu}(t)\|_{2}^2+&\leq \dfrac{1}{2}     \Vert \mathbf{u}_0 \Vert_2^2+\int_0^t \int_D f\cdot u_{\alpha,\nu} \,dx\,ds. \end{align}
    In particular, there exists $\mathbf{M}>0$ independent of $\alpha$ and $\nu$ such that
\begin{align}\label{uniform-est-Euler-passage}
  &  \text{ For any } t\in  [0,T]: \quad        \dfrac{1}{2}\|u_{\alpha,\nu}(t)\|_{2}^2\leq \mathbf{M}.
\end{align}
Thanks to \eqref{estimate-measurs},  we have also for a.e. $t\in [0,T]:$
  \begin{align}\label{estimate-measurs-Euler}
      \dfrac{1}{2}&\left(  \alpha \int_D\left\langle
\mu_{\alpha,\nu,t,x},\vert \cdot \vert^2\right\rangle
\,dx+\alpha \lambda_{\alpha,\nu,t}(D) \right)\\&+
\nu  \int_0^T [\int_D\left\langle
\mu_{\alpha,\nu, s,x},\vert \cdot \vert^2\right\rangle
\,dx+ \lambda_{\alpha,\nu,s}(D) ] ds  \le \mathbf{M}.\notag
\end{align}

As consequence of  the uniform estimate \eqref{uniform-est-Euler-passage} and \autoref{Thm-fund-YM}, we get the following result.
\begin{lemma}\label{YM-passage-euler}
There exists a subsequence (not relabeled) of  $( u_{\alpha,\nu})_{\alpha,\nu}$ and a   \textit{generalised Young measure} $(\sigma,\mathbf{m},\sigma^\infty)$ such that:
\begin{align}\label{cv-Yg-1-Euler}
    \mathbf{g}(u_{\alpha,\nu}) \,dx\,dt \stackrel{*}{\rightharpoonup}
\left\langle
\sigma,
\mathbf{g}
\right\rangle
\,dx\,dt
+
\left\langle
\sigma^\infty,
\mathbf{g}^\infty
\right\rangle\,\mathbf{m}, \text{      in the sense of measures,}  
\end{align}
 for any  $\mathbf{g}\in \mathcal{F}_2(Q_T).$
In particular, we have
     \begin{align}
         (u_{\alpha,\nu}\otimes u_{\alpha,\nu})\,dx\,dt  \stackrel{*}{\rightharpoonup}
\left\langle
\sigma,
\xi\otimes \xi
\right\rangle
\,dx\,dt
+
\left\langle
\sigma^\infty,
\theta\otimes \theta
\right\rangle\,\mathbf{m}
     \end{align}
     in the sense of measures. Moreover, it holds $\int_{Q_T}
\langle \sigma_{t,x},|\cdot|^2\rangle\,dx\,dt < \infty.$
\end{lemma}
Similarly to \autoref{prop-pro-measure} and 
 passing to the limit as $\alpha,\nu \to 0$ in \eqref{estimate-Euler-1}, we get
\begin{proposition}\label{prop-pro-measure-EULER}
\begin{enumerate}
    \item 
For any $ \varphi\in C_c(D), \xi \in C_c(]0,T[),$    we have
    \begin{align}\label{eq1-pf-energy-Prop}
     \int_0^T\int_D \varphi(x)\xi(t)\left\langle
\sigma_{t,x},\vert \cdot \vert^2
\right\rangle
\,dx\,dt
+  \int_0^T\int_D \varphi(x)\xi(t) d\mathbf{m} \leq  2\mathbf{M} \Vert \varphi\Vert_\infty\Vert \xi\Vert_1.
\end{align}
\item $\mathbf{m}$ admits the representation $$\mathbf{m}=\mathbf{m}_t(dx)\otimes dt, \quad [0,T] \to \mathcal{M}^+(\overline{D});\quad t\mapsto \mathbf{m}_t \text{ is  is a measurable function.} $$
\item The following energy inequality holds: for a.e.  $t\in [0,T]$:
\begin{align}\label{ineq-energy-EULER}
 \quad  \mathbf{E}(t):=\dfrac{1}{2} \Big(\int_D\left\langle
 \sigma_{t,x},\vert \cdot \vert^2\right\rangle
\,dx+ \mathbf{m}_t(D) \Big)   \le \dfrac{1}{2} \|\mathbf{u}_0\|_{2}^2  +\int_0^t\int_D f\cdot \langle \sigma,v\rangle dx\,ds.
\end{align}
 \end{enumerate}
\end{proposition} 
Similarly to \autoref{prop-con-in-time-sol} and using that
$\operatorname{div} u_{\alpha,\nu} $ converges, as $\alpha,\nu\downarrow 0$ , to $ \operatorname{div} \langle \sigma,v\rangle $ in the sense of distributions, we get the following result.
\begin{proposition}\label{prop-con-in-time-sol_EULER}
Set $\overline{u}(t,x)=\langle\sigma_{t,x} ,v\rangle.$ Then $\operatorname{div}\overline{u}=0$ in the sense of distributions, $
       \overline{u} \in C(0,T;H_w) \text{ and } \displaystyle\lim_{t\to 0}   \overline{u}(t) =\mathbf{u}_0 \text{ strongly in } H.$
\end{proposition}
\subsection{Proof of \autoref{THm-cv-to-Euler}}
The aim is to pass to the limit as $\nu,\alpha \to 0$ in \eqref{eq:MV-weak-Section-alpha-limit}. For the convenience of the reader, we rewrite \eqref{eq:MV-weak-Section-alpha-limit} as follows
\begin{equation}\label{eq-to-limit-Euler}
\begin{aligned}
&-\int_0^T\int_{D}
[u_{\alpha,\nu}\cdot\partial_t\varphi+\alpha
\left\langle
\mu_{\alpha,\nu},A
\right\rangle:\nabla\partial_t\varphi]\,dx\,dt
-\int_{D}[
u_0^\alpha\cdot\varphi(0)\,+\alpha
\nabla u_0^\alpha:\nabla\varphi(0)]\,dx
\\
&\quad
-\int_0^T\int_{D}
(u_{\alpha,\nu}\otimes u_{\alpha,\nu}):\nabla\varphi\,dx\,dt
-\alpha
\sum_{i,j,k=1}^{d}
\int_0^T\int_{D}
u_{k,\alpha,\nu}\, \left\langle
\mu_{\alpha,\nu},A
\right\rangle_{ij}
\partial_k\partial_j\varphi_i\,dx\,dt
\\
&\quad
+\alpha
\int_{Q_T}
\left\langle
\mu_{\alpha,\nu},
A^TA-AA^T
\right\rangle
:\nabla\varphi\,dx\,dt
+\alpha
\int_{Q_T}
\left\langle
\mu^\infty_{\alpha,\nu},
\theta^T\theta-\theta\theta^T
\right\rangle
:\nabla\varphi\,d\lambda_{\alpha,\nu}
\\
&\quad
+\nu
\int_0^T\int_{D}
\left\langle
\mu_{\alpha,\nu},A
\right\rangle:\nabla\varphi\,dx\,dt=
\int_0^T
( f,\varphi)dt
\end{aligned}
\end{equation}
for any
$
\varphi\in
C_c^\infty([0,T)\times D)^d$  and 
$\operatorname{div}\varphi=0.
$ First,  we have
\begin{align*}
    \vert \int_0^T\int_{D}\alpha
\left\langle
\mu_{\alpha,\nu},A
\right\rangle:\nabla\partial_t\varphi]\,dx\,dt \vert &\leq \alpha  (\int_0^T\int_D\left\langle
\mu_{\alpha,\nu},\vert A\vert^2
\right\rangle  \,dx\,dt)^{1/2}  (\int_0^T\Vert \nabla\partial_t\varphi\Vert_2^2 dt)^{1/2}\\
&\leq  \sqrt{\alpha \mathbf{M}}   (\int_0^T\Vert \nabla\partial_t\varphi\Vert_2^2 dt)^{1/2}\to 0 \text{ as } \alpha\to 0.
\end{align*}
From \eqref{Cauchy-initial-zer0}, we have  $\int_{D}[\alpha
\nabla u_0^\alpha:\nabla\varphi(0)]\,dx \to 0$ as $\alpha\to 0.$ Since  $\mu_{\alpha,\nu} \in L^\infty_w\bigl(Q_T;\mathcal{P}(\mathbb{R}^{d\times d})\bigr)$, Cauchy-Schwarz, \eqref{uniform-est-Euler-passage} and \eqref{estimate-measurs-Euler} give the following:
\begin{align*}
    \alpha \vert 
\sum_{i,j,k=1}^{d}
\int_0^T\int_{D}
u_{k,\alpha,\nu}\, \left\langle
\mu_{\alpha,\nu},A
\right\rangle_{ij}
\partial_k\partial_j\varphi_i\,dx\,dt\vert &\leq  \alpha C \Vert \mathcal{D}^2\varphi \Vert_\infty  \int_0^T  (\int_D\left\langle
\mu_{\alpha,\nu},\vert A\vert^2
\right\rangle  \,dx)^{1/2} \Vert u_{\alpha,\nu} \Vert_2 ds\\
&\leq 2\sqrt{\alpha} CT\mathbf{M}\Vert \mathcal{D}^2\varphi \Vert_\infty \to 0 \text{ as } \alpha\to 0,
\end{align*}
where $C>0$  (independent of $\alpha$ and $\nu$). Next, notice that
\begin{align*}
    \vert \nu
\int_0^T\int_{D}
\left\langle
\mu_{\alpha,\nu},A
\right\rangle:\nabla\varphi\,dx\,dt\vert &\leq \nu  (\int_0^T\int_D\left\langle
\mu_{\alpha,\nu},\vert A\vert^2
\right\rangle  \,dx\,dt)^{1/2}  (\int_0^T\Vert \nabla \varphi\Vert_2^2 dt)^{1/2}\\
&\leq \sqrt{\mathbf{M}\nu}(\int_0^T\Vert \nabla \varphi\Vert_2^2 dt)^{1/2} \to 0 \text{ as } \nu\to 0.
\end{align*}
We left with the term, where we should wither use \eqref{assumption-link-viscosity-elastic} or \eqref{assumption-link-viscosity-elastic-2}:
\begin{align*}
 \mathcal{Y}_{\alpha,\nu}(\varphi)=   \alpha
\int_{Q_T}
\left\langle
\mu_{\alpha,\nu},
A^TA-AA^T
\right\rangle
:\nabla\varphi\,dx\,dt
+\alpha
\int_{Q_T}
\left\langle
\mu^\infty_{\alpha,\nu},
\theta^T\theta-\theta\theta^T
\right\rangle
:\nabla\varphi\,d\lambda_{\alpha,\nu}
\end{align*}
Similarly to \eqref{unifrom-alpha-2} and \eqref{unifrom-alpha-3}, 
there exists $C>0$ independent of $\alpha$ and $\nu$ such that
\begin{align*}
    \vert \mathcal{Y}_{\alpha,\nu}(\varphi)\vert  &\leq \alpha C \Vert  \nabla\phi\Vert_\infty  \Big(\int_{Q_T} \left\langle
\mu_{\alpha,\nu},
\vert A\vert^2\right\rangle dx dt+\int_0^T\lambda_{\alpha,\nu,t}(D) dt \Big)\\
&\leq  \dfrac{\alpha}{\nu} C \Vert  \nabla\phi\Vert_\infty \nu \Big(\int_0^T\int_{D} \left\langle
\mu_{\alpha,\nu},
\vert A\vert^2\right\rangle dx dt+\int_0^T\lambda_{\alpha,\nu,t}(D) dt \Big)\\
&\leq \dfrac{\alpha}{\nu} C \Vert  \nabla\phi\Vert_\infty \mathbf{M} \to 0 \text{ as } \alpha \to 0,
\end{align*}
where we used \eqref{assumption-link-viscosity-elastic}.
Notice also that the same conclusion holds as $\nu \downarrow 0$ if \eqref{assumption-link-viscosity-elastic-2} holds.
Consequently, we can pass to the limit in \eqref{eq-to-limit-Euler} and get
\begin{align*}
    &-\int_0^T\int_{D}
    \langle\sigma,\xi\rangle \cdot \partial_t\phi\,dx\,dt
-\int_0^T\int_{D} 
    \langle\sigma,\xi\otimes\xi\rangle: \nabla\phi \,dx\,dt
    -\int_0^T\int_{D}
    \langle\sigma^\infty,
    \theta\otimes\theta\rangle: \nabla\phi\,d\mathbf{m}(x,t)
    \nonumber\\
    &=\int_{D} \mathbf{u}_0
  \cdot  \phi(0)\,dx+
\int_0^T
\int_D f\cdot\varphi \,dx\,dt,
    \end{align*}
    for every divergence-free test function
    $\phi\in C_c^\infty([0,T)\times D)^d$.

   \subsection*{Acknowledgements}  The research of  Y.T. is funded by the European Union (ERC, NoisyFluid, No. 101053472). Views and opinions expressed are however those of the author only and do not necessarily reflect those of the European Union or the European Research Council. Neither the European Union nor the granting authority can be held responsible for them.

 \bibliography{Sec-Grade-ref}{}
\bibliographystyle{plain}

\end{document}